\documentclass[11pt,a4paper]{amsart}
\usepackage{amsmath, amssymb}
\usepackage{amsthm}
\usepackage{amsfonts}
\usepackage{setspace}
\usepackage[a4paper, margin=0.95in]{geometry}
\usepackage{cite}
\usepackage{mathrsfs}
\usepackage{mathtools}
\usepackage{bm}
\usepackage{esint}
\usepackage{enumitem}
\usepackage[hidelinks]{hyperref}
\usepackage{needspace}
\newtheorem{theorem}{Theorem}[section]
\newtheorem{mainresult}{Theorem}

\newtheorem{proposition}[theorem]{Proposition}
\newtheorem{remark}[theorem]{Remark}
\newtheorem{corollary}[theorem]{Corollary}

\newtheorem{example}[theorem]{Example}
\newtheorem{definition}[theorem]{Definition}
\newtheorem{lemma}[theorem]{Lemma}
\def\Diff{\rm{{Diff}}}

\title[Liouvillian integrability of  complex cusp foliations]
{Liouvillian integrability of complex cusp foliations}
\author{César Camacho}
\address{Fundação Getúlio Vargas, Escola de Matemática Aplicada,
Rio de Janeiro, Brazil}
\email{cesar.camacho@fgv.br}
\author{Bruno Sc\'ardua}
\address{Instituto de Matem\'atica, Universidade Federal do Rio de Janeiro,
Rio de Janeiro, Brazil}
\email{bruno.scardua@gmail.com}
\date{}

\begin{document}
\raggedbottom

\begin{abstract}
We study germs of holomorphic foliations at the origin of
\(\mathbb C^2\) whose unique separatrix is the cusp
\(\Gamma=\{y^2+x^3=0\}\) and whose reduction has no saddle-nodes.
For the analytic normal form
\[
\omega_b=d(y^2+x^3)+b(x,y)(3y\,dx-2x\,dy),
\]
we characterize moderate generalized integrating factors by an
explicit differential equation for \(b\). We describe the analytic
obstruction to gluing leafwise primitives as a class in
\(H^1(U^*,\mathcal K_{X_b})\) and relate its vanishing to
Liouvillian integrability. For a prescribed logarithmic residue, we
also compare this analytic obstruction with an additive
cohomology class of the fundamental group of the regular central
component, acting through holonomy. We solve the synthesis problem
with prescribed affine data and show that the residues of
Liouvillian cusps without holomorphic first integrals are precisely
$1+k/6$, with $k\geq1$ and $\gcd(k,6)=1$, and we give their first
integrals in closed hypergeometric form. We classify the projective
holonomy groups of Liouvillian cusps: they are cyclic of order six or,
for a unique $k$ with $\gcd(k,6)=1$, an explicit group isomorphic to
the plane group $\mathbb Z[e^{2\pi i/3}]\rtimes\mathbb Z/6$, whose
elements tangent to the identity have order of contact $k+1$. Finally,
we prove that one nonseparatrix leaf closed off \(\Gamma\) and
accumulating at the origin already implies the existence of a
Liouvillian first integral, and that
Liouvillian integrability is invariant under topological equivalence
within this class of cusp foliations.
\end{abstract}

\thanks{This work is partially supported by Fundação Getúlio Vargas, School of Applied Mathematics - EMAp.}

\maketitle
\enlargethispage{2pt}

\section{Introduction and main results}

We study germs of complex analytic differential equations
\[
A(x,y)\,dx+B(x,y)\,dy=0
\]
at an isolated singularity \(0\in\mathbb C^2\). To such an equation we associate a foliation 
$\mathcal F$ which is induced by the vector field $X=B(x,y)\frac{\partial}{\partial x} - A(x,y) \frac{\partial}{\partial y}$. 
The separatrix theorem
\cite{Camacho-Sad} gives an analytic invariant curve germ $\Gamma$ through the
origin. The local dynamics of the corresponding foliation $\mathcal F$ is governed by the separatrix $\Gamma$ and by the degeneracy of the singularity. 
In the {\it nondegenerate case}, where $DX(0)$ is nonsingular, we have a smooth separatrix and the classification is given by Poincar\'e--Dulac normal form when the singularity lies in the Poincar\'e domain. In the (complementary) Siegel case,  the dynamical description is obtained from  results in  \cite{MatteiMoussu80} and  \cite{Camacho-Sadtopo}.

 A degenerate case of particular interest 
occurs when the first jet of \(\omega= A(x,y)\,dx+B(x,y)\,dy\) is nonzero and nilpotent.
In this case the separatrix $\Gamma$ need not be smooth. Indeed, 
after a linear change of coordinates and multiplication by a
nonzero constant, we can write
\(
j^1\omega=y\,dy.
\)
A theorem of Takens \cite{Takens1974} then gives formal coordinates in which
\(
\omega=d(y^2+x^n)+x^m\hat u(x)\,dy,\,  n\geq3,\, m\geq2,
\)
where \(\hat u\in\mathbb C[[x]]\) is a unit when the perturbation
term is nonzero; that term may also be absent.
This work is dedicated to the case $n=3$. 
\begin{definition}
{\rm We call $\mathcal F$  a {\it germ of cusp-type foliation} at \(0\in\mathbb C^2\) 
if $\mathcal F$ is formally equivalent to
\[
d(y^2+x^3)+x^m\hat u(x)\,dy=0,
\qquad
m\geq 2,\quad \hat u\in\mathbb C[[x]],\quad \hat u(0)\neq 0,
\]
or to the Hamiltonian germ $d(y^2+x^3)=0$.}
\end{definition}

Since $2m>3$, Proposition~1 and Theorem~3 of \cite{CerveauMoussu88} imply that
the reduction of an ordinary cusp singularity contains no
saddle-nodes and that it has a unique separatrix. This separatrix is analytic
(\cite{Camacho-Sad}) and, being formally equivalent to $\{y^2+x^3=0\}$, is
analytically equivalent to it, since $y^2+x^3$ is finitely determined. Thus, $\mathcal F$ is a  {\it generalized curve case} in the sense of \cite{CamachoLinsNetoSad}, and its  reduction of singularities follows that of the  curve germ $\{y^ 2 + x^3=0\}$. 
Analytic classification of such objects is studied in several works (\cite{BMS,Me,CerveauMoussu88}).  
Following \cite{CerveauMoussu88}, the reduction of singularities produces an invariant  exceptional divisor with three components, the central one containing three singularities of saddle type. 
Its corresponding holonomy group determines a finitely generated group of germs of
one-variable holomorphic diffeomorphisms, generated by periodic
maps $h_2$ and $h_3$ of order $2$ and $3$, called the \textit{projective holonomy group}. Following
\cite{CerveauMoussu88}, this group is our principal dynamical tool.

For a  germ of cusp-type foliation \(
d(y^2+x^3)+x^m\hat u(x)\,dy=0\), we have the following 
 analytic {\it cusp normal form} (see
Proposition~\ref{proposition:cusp-preparation} and
Lemma~\ref{lemma:maximal-ideal-cusp}):
\[
\mathcal{F}(b) : \omega(b) = d(y^2 + x^3) + b(x,y)(3y\,dx - 2x\,dy) = 0
\]
for some holomorphic function germ \(b(x,y)\) with \(b\in\mathfrak m_2\subset \mathcal O_2\), where
\(\mathfrak m_2=(x,y)\) is the maximal ideal (\cite{CerveauMoussu88}).
The generalized curve property and uniqueness of the separatrix  are ensured by the condition \(b\in\mathfrak m_2\). In what follows we work with the foliations \(\mathcal F(b)\), \(b\in\mathfrak m_2\) and study their integrability  under the following viewpoints:

\begin{itemize}
    \item[\textbf{a)}]  \textbf{Differential algebra}: we characterize
    cusp singularities admitting a Liouvillian first integral, give
    normal and synthesis results, and describe the analytic
    cohomological obstruction; see
    Proposition~\ref{proposition:Liouvillianfirst},
    Theorem~\ref{theorem:cohomological-characterization},
    and Lemma~\ref{lemma:general-synthesis}.

    \item[\textbf{b)}] \textbf{Dynamics}: we study variants of the
    theorem of Mattei--Moussu and cusp singularities exhibiting leaves
    that are closed outside the separatrix
    \(\Gamma=\{y^2+x^3=0\}\); see Theorem~\ref{Theorem:matteimoussu}.
\end{itemize}

Our principal conclusions are organized as four main results.
Theorem~\ref{theorem:cohomological-characterization}
characterizes germs of cusp foliations admitting a Liouvillian first
integral. This characterization is stated in terms of several
equivalent conditions, including the vanishing of a canonical
analytic obstruction in a cohomology group  \(H^1(U^*,\mathcal K_{X_b})\). Motivated by
this result, we next consider the synthesis of cusp foliations
admitting Liouvillian first integrals with prescribed affine data.
Theorem~\ref{theorem:nonresonant-synthesis} gives the nonresonant
and resonant synthesis, including the compatibility condition,
the freedom in the resonant coefficient, and the sharp residue
classification for cusps without a holomorphic first integral.
Theorem~\ref{Theorem:matteimoussu} is an integrability  theorem for cusp type foliation germs:
it derives Liouvillian integrability from the existence of a
nonseparatrix leaf closed off the cusp and accumulating at the origin.
Theorem~\ref{theorem:holonomy-classification} classifies the projective
holonomy groups of Liouvillian cusps and relates the index $k$ of
Theorem~B(3) to the order of contact of the holonomy group with the
identity.
For a prescribed residue, we also compare the analytic obstruction
with the additive cocycle on the fundamental group of the regular
central component; see
Proposition~\ref{proposition:projective-holonomy-obstruction}.

\subsection{Main results}
Our first result characterizes the existence of a Liouvillian first
integral by the vanishing of an analytic cohomological
obstruction.
Before stating it, we shall introduce some notation.
\subsubsection{The additive cocycle of local leafwise
primitives}
\label{subsec:local-primitives}
Let $U$ be a  small connected  neighborhood of the origin in
$\mathbb C^2$, and put $U^*=U\setminus\{0\}$. If $X$ is a
holomorphic vector field on $U$ whose only zero is the origin, set
\[
\mathcal K_X
=
\ker\bigl(X:\mathcal O_{U^*}\longrightarrow\mathcal O_{U^*}\bigr).
\]
The field \(X\) is nonsingular on \(U^*\), and the holomorphic flow-box
theorem makes the morphism \(X:\mathcal O_{U^*}\to
\mathcal O_{U^*}\) locally surjective. Hence the exact sequence
\[
0\longrightarrow\mathcal K_X
\longrightarrow\mathcal O_{U^*}
\xrightarrow{\,X\,}\mathcal O_{U^*}
\longrightarrow0
\]
defines a connecting homomorphism
\[
\delta_X:\mathcal O(U^*)\longrightarrow
H^1(U^*,\mathcal K_X).
\]
For \(R\in\mathcal O(U^*)\), choose local solutions
\(X(\phi_i)=R\) on flow boxes \(U_i\).  The differences
\(\phi_i-\phi_j\) form a cocycle with values in
\(\mathcal K_X\) representing \(\delta_X(R)\).  Thus
\(\delta_X(R)=0\) means precisely that the local leafwise
primitives can be modified by local first integrals and glued to a
holomorphic solution on \(U^*\).
\subsubsection{The Euler and Hamiltonian operators} Let now 
\[
\mathcal F(b):
\omega_b=d(y^2+x^3)+b(x,y)(3y\,dx-2x\,dy)=0
\]
be a germ of cusp-type foliation at \(0\in\mathbb C^2\), with
\(b\in\mathcal O_2, \, b(0,0)=0\).
Put
\[
f=y^2+x^3,
\]
\[
E=2x\frac{\partial}{\partial x}
  +3y\frac{\partial}{\partial y},
\qquad
H=2y\frac{\partial}{\partial x}
  -3x^2\frac{\partial}{\partial y},
\]
and
\[
X_b=H-bE,\qquad
R_{b,\alpha}=(6\alpha-5)b-E(b).
\]
Let \(U\) be a sufficiently small neighborhood of the origin, put
\(U^*=U\setminus\{0\}\), and define
\[
\mathcal K_{X_b}
=
\ker\left(
X_b:\mathcal O_{U^*}\longrightarrow\mathcal O_{U^*}
\right).
\]

\subsubsection{Moderate generalized integrating factors}
Let $\omega\in \Omega^1 (\mathbb C^2,0)$ be a germ of holomorphic 1-form 
at the origin $0 \in \mathbb C^2$. 
\begin{definition}[Moderate generalized integrating factor]
{\rm A {\it generalized integrating factor} for \(\omega\) is a meromorphic 
\(1\)-form \(\eta\), defined in a neighborhood of the origin, such
that
\begin{enumerate}
    \item \(d\omega=\eta\wedge\omega\);
    \item \(d\eta=0\).
\end{enumerate}
If, moreover, \(\eta\) has only simple poles, it is called a
\emph{moderate generalized integrating factor}.}
\end{definition}

\subsubsection{The additive holonomy cocycle}
Let $\pi$ be the three blow-ups cusp reduction (\cite{CerveauMoussu88}), denote by $D_0^*$ be the regular part
of its central component, and choose a transversal $(\Sigma,0)$
at $q\in D_0^*$. Put $\Pi=\pi_1(D_0^*,q)$ and let
$\rho:\Pi\to\mathrm{Diff}(\Sigma,0)$ be its holonomy representation.
For the transformed equation $Y(\widetilde\phi)=\widetilde R_{b,\alpha}$,
define $P^\alpha_\gamma(z)$ as the integral along the leafwise lift
of $\gamma\in\Pi$ starting at $z$ of the leafwise form $\beta_\alpha$
characterized by $\beta_\alpha(Y)=\widetilde R_{b,\alpha}$.
Equivalently, it is the increment of a local solution continued
along that lift. The form is independent of the saturated local
generator used to write the transformed equation.
The resulting holomorphic germs satisfy
\[
P^\alpha_{\gamma\delta}
=P^\alpha_\gamma\circ\rho(\delta)+P^\alpha_\delta,
\]
where $\gamma\delta$ traverses $\delta$ first. They define
$[P^\alpha]\in H^1(\Pi,\mathcal O_{\Sigma,0})$ for the right
action $a\cdot\gamma=a\circ\rho(\gamma)$.

\begin{mainresult}[Characterization of  Liouvillian integrable cusps]
\label{theorem:cohomological-characterization}
Let $\mathcal F$ be a germ of cusp-type foliation at \(0\in\mathbb C^2\), say 
$\mathcal F = \mathcal F(b)$, with
\(b\in\mathfrak m_2\subset \mathcal O_2\).
Then the following conditions are equivalent:
\begin{enumerate}
\item \(\mathcal F\) admits a nonconstant Liouvillian first
integral;

\item there are  \(\alpha\in\mathbb C\) and
\(\phi\in\mathcal O_2\) solutions to the homological equation 
\[
X_b(\phi)=R_{b,\alpha};
\]

\item there exists \(\alpha\in\mathbb C\) such that the canonical
class
\[
\delta_{X_b}(R_{b,\alpha})
\in H^1(U^*,\mathcal K_{X_b})
\]
vanishes for some sufficiently small ball \(U\) on which the data
are defined;

\item there exist \(\alpha\in\mathbb C\) and
\(\phi\in\mathcal O_2\) such that
\[
\eta=\alpha\frac{d(y^2+x^3)}{y^2+x^3}+d\phi
\]
is a moderate generalized integrating factor for \(\omega_b\).
\item there exists $\alpha\in\mathbb C$ such that
\[
[P^\alpha]=0\quad\text{in}\quad H^1(\Pi,\mathcal O_{\Sigma,0}).
\]
\end{enumerate}
Whenever these conditions hold,
\[
d\left(
e^{-\phi}(y^2+x^3)^{-\alpha}\omega_b
\right)=0.
\]
\end{mainresult}

Our second result gives the synthesis with prescribed affine data.
Write $\mathcal P_m$ for the polynomials of weighted degree $m$,
with weights $\deg x=2$, $\deg y=3$, and put
$\mathcal S=\{0,2,3,4,\ldots\}$; for $m\notin\mathcal S$ set
$\mathcal P_m=0$. For a holomorphic germ $\psi$, let $\psi_m$
denote its weighted homogeneous component.
\begin{mainresult}[Synthesis]
\label{theorem:nonresonant-synthesis}
Let $\alpha\in\mathbb C$, $\phi\in\mathcal O_2$, and put
$N=6\alpha-5$ and $\psi=e^{-\phi}$. Consider coefficients
$b\in\mathfrak m_2$ for which $\alpha\,df/f+d\phi$ is a moderate
generalized integrating factor of $\omega_b$.
\begin{enumerate}
\item If $N\notin\{2,3,4,\ldots\}$, there is exactly one such $b$.
The resulting foliation admits a reduced holomorphic first integral
$G=fv$, with $v\in\mathcal O_2^*$, and is analytically equivalent
to $df=0$.
\item If $N\in\{2,3,4,\ldots\}$, such coefficients exist precisely
when $H(\psi_{N-1})=0$. When they exist, they form the affine space
$b_0+\psi^{-1}\mathcal P_N$, where $b_0$ is any one solution.
All solutions are convergent. The compatibility condition means
$\psi_{N-1}=cf^j$ when $N-1=6j$, and $\psi_{N-1}=0$ otherwise.
\item For a Liouvillian cusp without a holomorphic first integral,
the moderate generalized integrating factor is unique and its residue is
\[
\alpha=1+\frac{k}{6},\qquad k\geq1,\quad \gcd(k,6)=1.
\]
Every such residue occurs, already with $\phi=0$ and
$b\in\mathcal P_{k+1}$: for such $b$ the factor $\alpha\,df/f$ is
admissible, and there is no holomorphic first integral exactly when
$b\notin H(\mathcal P_k)$, a hyperplane of $\mathcal P_{k+1}$. The index
$k+1$ is the order of contact of the projective holonomy group with the
identity (Theorem~D), so that $k+1=6\alpha-5$, and for
$b\in\mathcal P_{k+1}$ an explicit hypergeometric first integral is
given in Proposition~\ref{proposition:explicit-hypergeometric}.
\end{enumerate}
In all cases the synthesized foliation is of cusp type and
$d(\psi f^{-\alpha}\omega_b)=0$.
\end{mainresult}
Thus the nonresonant synthesis produces foliations admitting a
holomorphic first integral. Liouvillian cusps without a holomorphic
first integral arise in the resonant case; see
Proposition~\ref{proposition:homogeneous-integrability} and
Example~\ref{example:resonant-nonholomorphic}.
The coefficientwise construction and the proof of Theorem~B are
given in Section~\ref{section:synthesis}.

\Needspace{11\baselineskip}
Our third result shows that the existence of a single leaf closed
outside the cusp separatrix and accumulating at the origin forces
Liouvillian integrability.
\begin{mainresult}[Integrability theorem]
\label{Theorem:matteimoussu}
Let \(\mathcal{F}: d(y^2 + x^3) + \ldots = 0\) be a germ of cusp singularity at \(0 \in \mathbb{C}^2\).
Let \(\Gamma=\{y^2+x^3=0\}\).
\begin{enumerate}
\item Assume that, in a sufficiently small representative \(U\),
\(\mathcal F\) has a leaf \(L\not\subset\Gamma\) that is closed in
\(U\setminus\Gamma\) and satisfies \(0\in\overline L^{\,U}\).
Equivalently, \(\overline L^{\,U}\setminus L\subset\Gamma\),
and the closure contains the origin.
Then \(\mathcal F\) admits a nonconstant Liouvillian first integral.
\item Assume that, in one sufficiently small representative \(U\),
there is a sequence of nonseparatrix leaves \(L_j\), each closed
in \(U\), and points \(p_j\in L_j\) with \(p_j\to0\).
Then \(\mathcal F\) admits a nonconstant holomorphic first integral.
\end{enumerate}

\end{mainresult}

\Needspace{14\baselineskip}
Our fourth result describes the projective holonomy group itself.
Put $\varepsilon=e^{2\pi i/3}$ and, for $k\geq1$ with $\gcd(k,6)=1$,
\[
\iota(z)=\varepsilon z,\qquad
\sigma_k(z)=\frac{-z}{(1-z^k)^{1/k}},\qquad
G_k=\langle\iota,\sigma_k\rangle ,
\]
where the root is the branch equal to $1$ at the origin. In the
coordinate $w=z^{-k}$ one has $\iota(w)=\varepsilon^{-k}w$ and
$\sigma_k(w)=1-w$.
\begin{mainresult}[Trichotomy for the holonomy of  a cusp foliation]
\label{theorem:holonomy-classification}
Let $\mathcal F(b)$ be a cusp-type foliation and let
$G=\langle h_2,h_3\rangle$ be its projective holonomy group, with
$h_2'(0)=-1$ and $h_3'(0)=\varepsilon$. Exactly one of the following
holds.
\begin{enumerate}
\item $G$ is finite. Then $G$ is cyclic of order six, holomorphically
conjugate to $\langle e^{2\pi i/6}z\rangle$. This happens if and only if
$\mathcal F(b)$ has a holomorphic first integral.
\item $G$ is solvable and infinite. Then there is a unique $k\geq1$ with
$\gcd(k,6)=1$ such that $G$ is holomorphically conjugate to $G_k$, with
$h_3\mapsto\iota$ and $h_2\mapsto\sigma_k$. In the coordinate
$w=z^{-k}$, $G_k$ acts by Euclidean motions of $\mathbb C$ and is the
plane group $p6\cong\mathbb Z[\varepsilon]\rtimes\mathbb Z/6$. The
subgroup $G^{(1)}$ of germs tangent to the identity is its translation
lattice, isomorphic to $\mathbb Z^2$, and every nonidentity
$g\in G^{(1)}$ satisfies $g(z)=z+cz^{k+1}+O(z^{k+2})$ with $c\neq0$. The
foliation has a Liouvillian first integral but no holomorphic one, and
the residue of its moderate generalized integrating factor is
$\alpha=1+k/6$, that is, $6\alpha-5=k+1$. Conversely, for every such
$k$ and every $b\in\mathcal P_{k+1}\setminus H(\mathcal P_k)$ the
holonomy group is conjugate to $G_k$.
\item $G$ is not solvable. Then $\mathcal F(b)$ has no Liouvillian first
integral. This case occurs: there are $f,g\in\operatorname{Diff}(\mathbb C,0)$
with $f'(0)=-1$, $g'(0)=\varepsilon$, $f^2=g^3=\mathrm{id}$ and
$\langle f,g\rangle\cong\mathbb Z/2*\mathbb Z/3$, and every such group is
the projective holonomy group of a foliation $\mathcal F(b)$
\cite[\S3, p.~223 and Theorem~2]{CerveauLoray1998}.
\end{enumerate}
All these cases occur. In particular, the solvable groups that occur are exactly $\mathbb Z/6$
and the groups $G_k$, $\gcd(k,6)=1$.
\end{mainresult}

Examples are given illustrating each of our results in Theorems A,B,C and D (see \S~\ref{subsec:examples} and Example~\ref{example:theorem C}). 
As a further dynamical application, we prove in
Theorem~\ref{theorem:topological-invariance-liouvillian} that
Liouvillian integrability is invariant under topological equivalence
of cusp-type foliations.

\section{Cusp-type singularities}

 Recall that
the expressions \emph{cusp singularity} and
\emph{cusp-type foliation} mean that the foliation has
the cusp as its unique separatrix and its reduction contains no
saddle-nodes. Under the
standing hypotheses of a nonzero nilpotent first jet, unique
ordinary cusp separatrix, and absence of saddle-nodes, the analytic
preparation and reduction of Cerveau--Moussu
\cite[\S3, Theorem~3 and Proposition~1, pp.~470--473]{CerveauMoussu88} give the cusp model below.
The minimal embedded reduction of \(\Gamma=\{y^2+x^3=0\}\)
consists of three point blow-ups and three invariant projective
lines \(D_1,D_0,D_2\). The multiplicities of the total transform
of \(y^2+x^3\) on the first, second, and central components are
\(2,3,6\), respectively. The central component \(D_0\) contains
\[
P_3=D_1\cap D_0,\qquad Q=D_0\cap\widetilde\Gamma,
\qquad P_2=D_2\cap D_0.
\]
The subscripts of $P_2,P_3$ indicate their holonomy orders.
Their Camacho--Sad indices along \(D_0\) are respectively
\(-1/3,-1/6,-1/2\). Thus all three reduced singularities are
resonant saddles. The two corners admit monomial first integrals;
their holonomy along \(D_0\) is periodic, of order \(3\) at \(P_3\)
(the corner on the component of multiplicity \(2\)) and of order \(2\)
at \(P_2\) (the corner on the component of multiplicity \(3\)).
The reduced cusp geometry for the normalized family is also checked
in Lemma~\ref{lemma:maximal-ideal-cusp} and the two final-blow-up
charts in Lemma~\ref{lemma:transformed-right-hand-side}.

We shall also use the following normal form.
\begin{proposition}[Cusp preparation]
\label{proposition:cusp-preparation}
A \(1\)-form
\(\omega=A(x,y)\,dx+B(x,y)\,dy\) admitting the cusp
\(y^2+x^3=0\) as a separatrix can be written in the form
\[
\omega = a(x,y) d(y^2 + x^3) + b(x,y)(3y dx - 2x dy)
\]
where $a(x,y), b(x,y)$ are holomorphic.

Under the standing hypothesis that the dual vector field has a
nonzero nilpotent first jet, if, moreover,
\begin{enumerate}
\item \(\omega\) is free of saddle-nodes; and
\item its only separatrix is the cusp \(y^2+x^3=0\),
\end{enumerate}
then \(a(x,y)\) is a unit and \(b(0,0)=0\). Thus we may assume that
\[
\omega(x,y)  = \omega_b (x,y) := d(y^2 + x^3) + b(x,y)(3y dx - 2x dy)
\]
for a holomorphic function $b(x,y)\in \mathfrak m_2\subset \mathcal O_2$.
\end{proposition}
\begin{proof}
Put \(f=y^2+x^3\), \(\theta=3y\,dx-2x\,dy\), and use the fields
\(E,H\) introduced above. Invariance of \(\Gamma\) gives
\(f\mid\omega(H)\). On the smooth cusp the fields \(E\) and
\(H\) are parallel and nonzero, so \(\omega(E)\) also vanishes
there and \(f\mid\omega(E)\). Since
\[
\omega=\frac{\omega(E)}{6f}\,df
      +\frac{\omega(H)}{6f}\,\theta
\]
off \(\Gamma\), these quotients give the holomorphic coefficients
\(a,b\). The linear part of the dual vector field is
\[
\begin{pmatrix}-2b(0)&2a(0)\\0&-3b(0)\end{pmatrix}.
\]
Nilpotence forces \(b(0)=0\), and the nonzero first jet then gives
\(a(0)\ne0\). Dividing by \(a\) proves the normal form.
\end{proof}
Such a \(1\)-form has the reduction described above.
The \textit{projective holonomy} is defined as the group $\langle h_2,h_3\rangle$ generated by the holonomy maps $h_3,h_2$ associated, respectively, to the singularities $P_3$ and $P_2$ and their local separatrices contained in the central projective line $D_0$.
We choose $h_3$ as the inverse of the holonomy of a positively oriented
loop around $P_3$; the order-two generator is unaffected by inversion.
The maps $h_2,h_3$ are such that
\[
h_2'(0)=-1,\qquad h_3'(0)=e^{2\pi i/3},\qquad
h_2^2=h_3^3=\operatorname{Id}.
\]
The classification of such holonomy groups is discussed in
\cite[\S\S1--3, in particular \S3.4, pp.~473--474]{CerveauMoussu88}. In the arguments below we
distinguish finite, solvable nonabelian, and nonsolvable projective
holonomy. All three cases occur; in particular, nonsolvable projective holonomy is realized by cusp-type foliations (the free product $\mathbb Z/2*\mathbb Z/3$ occurs, \cite[\S3, p.~223 and Theorem~2]{CerveauLoray1998}).

\section{Liouvillian integration of cusp singularities}
Let $\mathcal F$ be a germ of foliation at $0\in \mathbb C^2$ given by 
a holomorphic 1-form $\omega= A dx + B dy$ with an isolated zero at the origin.
We use the differential field $\mathcal M_m$ of meromorphic germs
at $0\in\mathbb C^m$, with its commuting partial derivatives.
A Liouvillian germ belongs to a Liouvillian extension of this field;
see Singer \cite{Singer1992} and the local formulation in
\cite{ScarduaJPAA2011}.
\begin{definition}
A Liouvillian first integral of $\omega=0$ is a nonconstant
Liouvillian germ $F$ satisfying $dF\wedge\omega=0$ wherever defined.
As usual, $F$ is considered on a connected open set where it is defined, with
the Liouvillian extension taken over the meromorphic functions on that set.
\end{definition}
\begin{proposition}[\cite{Nicolau-Paul}]
\label{proposition:elementaryintegral}
A nondicritical holomorphic foliation germ in $\mathbb C^2$ whose
reduction has no saddle-nodes admits a Liouvillian first integral
if and only if its defining form admits a moderate generalized
integrating factor.
\end{proposition}
Indeed, if $d\omega=\eta\wedge\omega$ and $d\eta=0$, the form
$\omega/\exp(\int\eta)$ is closed, and a primitive gives the
Liouvillian first integral. We shall make this construction explicit
for cusp foliations.

We shall now study the class of cusp singularities admitting a Liouvillian first integral. More precisely, we shall consider foliations $\mathcal{F}(b)$ given by 1-forms
\[
\omega_b := d(y^2 + x^3) + b(x,y)(3y dx - 2x dy)
\]
where $b(x,y)$ is holomorphic and the foliation $\mathcal{F}(b): \omega_b = 0$ is free of saddle-nodes and has the cusp $y^2 + x^3 = 0$ as the only separatrix.

Given a generalized integrating factor \(\eta\) for \(\omega\), a
Liouvillian first integral is obtained locally by
\[
F=\int\frac{\omega}{\exp\left(\int\eta\right)}.
\]

\subsection{Solvable groups of germs of holomorphic diffeomorphisms}
We shall now develop some material which we will use in the characterization of 
cusps admitting Liouvillian first integrals. More precisely we study their projective 
holonomy group and some constructions associated with it.  
We denote by \(\mathrm{Diff}(\mathbb C,0)\) the group of germs of
holomorphic diffeomorphisms at the origin and by
\(\widehat{\mathrm{Diff}}(\mathbb C,0)\) the group of formal
diffeomorphisms
\[
h(z) = \sum_{j=1}^{\infty} a_j z^j, \quad a_1 \neq 0,
\]
with respect to composition. Thus the series defining an element of
\(\mathrm{Diff}(\mathbb C,0)\) is convergent, whereas no convergence is
required in \(\widehat{\mathrm{Diff}}(\mathbb C,0)\).

A group \(G < \widehat{\mathrm{Diff}}(\mathbb C,0)\) is solvable if the sequence
\[
G_1 := [G, G], \quad G_{n+1} := [G_n, G_n]
\]
satisfies
\[
G_n = \{\operatorname{Id}\} \quad \text{for } n \text{ sufficiently large}.
\]

\begin{proposition}[{\cite{CerveauMoussu88}}]
\label{prop:solvable-equivalences}
For a subgroup \(G < \widehat{\mathrm{Diff}}(\mathbb C,0)\), the following are equivalent:
\begin{enumerate}
    \item \(G\) is solvable.
    \item The group of commutators \(G_1 = [G, G]\) is abelian.
    \item The group \(G^{(1)} := \{ g \in G : g' (0) = 1 \}\) is abelian.
    \item The group is abelian or in the nonabelian case there exist \(k \in \mathbb{N}\) and a formal diffeomorphism \(\hat\varphi \in \widehat{\mathrm{Diff}}(\mathbb C,0)\) such that
    \[
    \hat\varphi G \hat\varphi^{-1} \subset H_k=
\left\{
h_{\lambda,\mu}(z)
=
\frac{\lambda z}
     {(1+\mu z^k)^{1/k}};
\quad
\lambda\in\mathbb C^*,\ \mu\in\mathbb C
\right\}.
    \]
\end{enumerate}
\end{proposition}

For the convergence question we use the exceptional groups of
Cerveau and Moussu. Given \(k\geq1\) and a primitive \(2k\)-th root
of unity \(\zeta\), with \(\zeta^k=-1\), put
\[
X_{k,0}=z^{k+1}\frac{\partial}{\partial z},
\qquad
G_{\zeta,k}
=
\left\langle z\mapsto\zeta z,\ \exp(X_{k,0})\right\rangle .
\]
The time-one map is
\[
\exp(X_{k,0})(z)
=\frac{z}{(1-kz^k)^{1/k}},
\]
where the root denotes the germ equal to \(1\) at the origin.

\begin{lemma}[Exceptional groups and cusp holonomy]
\label{lemma:exceptional-group-not-cusp-holonomy}
No nonabelian subgroup of $G_{\zeta,k}$ is generated by two elements
$h_2,h_3$ satisfying $h_2^2=h_3^3=\operatorname{Id}$.
\end{lemma}

\begin{proof}
Put $R(z)=\zeta z$ and $T=\exp(X_{k,0})$. Since
$R_*X_{k,0}=-X_{k,0}$, we have $RTR^{-1}=T^{-1}$ and every
element is $R^jT^n$, with $j\in\mathbb Z/(2k\mathbb Z)$ and
$n\in\mathbb Z$. If $R^jT^n$ has order three, its derivative
$\zeta^j$ has order three, so $j$ is even. Thus $R^j$ commutes
with $T$, and the cube is $R^{3j}T^{3n}=T^{3n}$, since $\zeta^{3j}=1$. The infinite order of $T$
forces $n=0$. Hence every order-three element is a central power
of $R$. A subgroup generated by elements of orders two and three
is therefore abelian, of order at most six.
\end{proof}

\begin{theorem}[Cerveau--Moussu rigidity theorem
{\cite[Theorem~1 and Corollary~1.1]{CerveauMoussu88}}]
Let
\[
G,\widehat G<\mathrm{Diff}(\mathbb C,0)
\]
be non-abelian groups of analytic germs, and suppose that
\(\widehat\varphi\in\widehat{\mathrm{Diff}}(\mathbb C,0)\) is a
formal conjugacy:
\[
\widehat\varphi G\widehat\varphi^{-1}=\widehat G.
\]
Then either \(\widehat\varphi\) is convergent, or \(G\) (and hence
\(\widehat G\)) is formally conjugate to one of the exceptional
groups \(G_{\zeta,k}\) described above.
\end{theorem}
In particular, we obtain:

\Needspace{8\baselineskip}
\begin{corollary}
\label{corollary:analytic-Hk-model}
Let \(G=\langle h_2,h_3\rangle<\mathrm{Diff}(\mathbb C,0)\), where
\(h_2\) and \(h_3\) have orders \(2\) and \(3\), respectively. Suppose
that \(G\) is solvable. Then the following possibilities occur:
\begin{enumerate}
    \item \( G \) is finite.
    \item \( G \) is solvable non-abelian and holomorphically conjugate to a subgroup of
    \(
    H_{k}
    \)
    for some \( k \in \mathbb{N} \).
\end{enumerate}
\end{corollary}

\begin{proof}
     Assume that \( G \) is abelian. Since \( G = \langle h_2,h_3\rangle \) and both are periodic, it follows that \( G \) is finite of order \( |G| = 6 \).

Assume now that \( G \) is solvable and non-abelian.
There is a formal conjugacy
\(\hat{\varphi}\in\widehat{\mathrm{Diff}}(\mathbb C,0)\) which maps
\(G\) onto a subgroup of \(H_k\), for some \(k\in\mathbb N\).

If \(\widehat\varphi\) were divergent, the exceptional alternative
in the rigidity theorem would make \(G\) formally conjugate to an
exceptional group. Since \(G\) is generated by elements of orders
\(2\) and \(3\), this contradicts
Lemma~\ref{lemma:exceptional-group-not-cusp-holonomy}. Hence
\(\widehat\varphi\) is convergent.
\end{proof}

\begin{remark}[Adapted cover]
\label{remark:adapted-cover}
The following choices are used in Lemma~\ref{lemma:finite-holonomy} and in
the proof of Lemma~\ref{lemma:lift}. Their only purpose is that all
nonempty pairwise intersections of the pieces of the cover are connected, so
that the identity principle applies. Let $N_0$ be an open neighborhood of
$D^*$. We choose, in this order:
\begin{enumerate}
\item[(a)] \emph{Corners.} For $q\in\{P_3,Q,P_2\}$, coordinates $(x,y)$ near
$q$ with $D=\{y=0\}$ and $C_q=\{x=0\}$ the other invariant axis; radii
$0<\rho<\varepsilon'<\varepsilon$; and $\delta>0$ so small that
$\{\varepsilon'\le|x|\le\varepsilon,\ |y|\le\delta\}\subset N_0$ (possible
because $N_0$ is a neighborhood of the compact set
$\{y=0,\ \varepsilon'\le|x|\le\varepsilon\}$). Put
$B_q=\{|x|<\varepsilon,\ |y|<\delta\}$, the collar
$A_q=\{\varepsilon'<|x|<\varepsilon,\ |y|<\delta\}\subset N_0$, and let $B_q^+$
be the concentric bidisc of twice the radii; we take the $B_q^+$ pairwise
disjoint.
\item[(b)] \emph{Adjacent components.} Let $C\in\{D_1,D_2\}$ and
$q=C\cap D$. In the chart of~(a), $C=\{x=0\}$ and $y$ is a coordinate on
$C$. Fix $0<\varepsilon_2<\delta$ and put
$B_C=C\setminus\{|y|\le\varepsilon_2\}$, an open disc whose closure is
disjoint from $D$ and contains no singular point. Fix a compact
neighborhood $K_C$ of $\overline{B_C}$ such that
$K_C\cap B_q^+\subset\{|y|>\varepsilon_2/2,\ |x|\le\rho\}$, disjoint from $D$
and from the $B_{q'}^+$, $q'\ne q$, and such that $K_{D_1}\cap K_{D_2}=\emptyset$
(possible, since $\overline{B_{D_1}}$ and $\overline{B_{D_2}}$ are disjoint
compact sets).
\item[(c)] \emph{The tube $N$.} Replace $N_0$ by $N_0\setminus\bigcup_CK_C$;
this does not affect $A_q$. Since $D^*\cap B_q^+=\{y=0,\ 0<|x|<2\varepsilon\}$,
there is a continuous $r_q:(0,2\varepsilon)\to(0,2\delta)$ with
$P_q=\{0<|x|<2\varepsilon,\ |y|<r_q(|x|)\}\subset N_0$,
$r_q<\varepsilon_2/2$ on $(0,\rho]$, and $r_q\ge\delta$ on
$[\varepsilon',\varepsilon]$. Put
\[
N=\Bigl(N_0\setminus\bigcup_q\overline{B_q}\Bigr)\cup\bigcup_qP_q .
\]
It is an open neighborhood of $D^*$ contained in $N_0$, and since the
$B_q^+$ are disjoint,
$N\cap B_q=\{0<|x|<\varepsilon,\ |y|<\min(r_q(|x|),\delta)\}$. This set is
connected and contains $A_q$.
\item[(d)] \emph{Product neighborhoods.} The closed disc $\overline{B_C}$ is
compact, simply connected, free of singular points and of holonomy, so it
has a neighborhood $\overline{B_C}\times\Delta_{\rho_1}\subset K_C$ in which
the plaques are $\overline{B_C}\times\{u\}$. The corner $q=C\cap D$ is $P_3$ or $P_2$, and the holonomy along $D$ at $q$
is that of $h_3$ or $h_2$, hence periodic; so $q$ is linearizable, and we take
the coordinates of~(a) at $q$ to be linearizing, with first integral
$F_q=x^{p}y^{n}$, $\gcd(p,n)=1$. The holonomy of $C$ around $q$ is the
rotation $x\mapsto e^{-2\pi i n/p}x$ and is trivial, because $C\setminus\{q\}$
contains $B_C$ and is a disc without singular points; this forces $p=1$, so
$F_q=x\,y^n$ with $n\ge1$. Shrinking $\rho_1$ if necessary, we assume
$\rho_1<\rho\,\varepsilon_2^{\,n}$, and take on $W_C=B_C\times\Delta_{\rho_1}$ the plaque coordinate $u$ equal to
$F_q$ on the transversal $\{y=y_0\}$ (where $F_q=y_0^nx$ is injective in
$x$), transported along plaques; as $F_q$ is constant on plaques of
$W_C\cap B_q$, $u=F_q$ on $W_C\cap B_q$. Write $\Omega=a'\,du$ on $W_C$
(and $\widetilde\omega=a\,du$ with $a$ nowhere zero). In the coordinates
$(y,u)$, since $x=u/y^n$ and $|u/y^n|<\rho_1\varepsilon_2^{-n}<\rho<\varepsilon$
for $|y|>\varepsilon_2$,
\[
W_C\cap B_q=\{\varepsilon_2<|y|<\delta\}\times\Delta_{\rho_1},
\]
an annulus times a disc: it is connected, and each plaque meets it in an
annulus.
\end{enumerate}
Then $N\cap W_C=\emptyset$, because $W_C\subset K_C$ and $N\cap K_C=\emptyset$
by~(c). Moreover $W_{D_1}\cap W_{D_2}=\emptyset$, since $K_{D_1}\cap K_{D_2}=\emptyset$
by~(b). Finally $W_C\cap B_{q'}=\emptyset$ for
$q'\ne q$. Hence the pieces $N$, $B_q$, $W_C$ cover a neighborhood of the
exceptional divisor, their only nonempty pairwise intersections are the
connected sets $N\cap B_q$ and $W_C\cap B_q$, and there are no triple
intersections. In particular, two closed meromorphic forms, or two
holomorphic functions, defined on the pieces and agreeing on a nonempty open
subset of each of these intersections, glue to a single object.
\end{remark}

\begin{lemma}[Finite holonomy and holomorphic first integrals]
\label{lemma:finite-holonomy}
Let $\mathcal F$ be a cusp-type foliation whose projective holonomy group
$G=\langle h_2,h_3\rangle$ is finite. Then $G$ is cyclic of order six and
$\mathcal F$ has a nonconstant holomorphic first integral. By
Lemma~\ref{lemma:reduced-first-integral}, it has a reduced one.
\end{lemma}

For the cusp, the statement that the holonomy group is abelian and
generated by periodic elements if and only if there is a holomorphic first
integral is recorded in \cite[Remarque~1, p.~477]{CerveauMoussu88}, where
it is attributed to an argument of Mattei--Moussu. See also the topological
criterion \cite[Th\'eor\`eme~B, p.~473]{MatteiMoussu80}: an integrable germ
has a holomorphic first integral if and only if its foliation is simple,
that is, its leaves are closed off the singular set and at most countably
many of them are adherent to the origin. We give the argument, in the
notation of the reduction recalled in Section~2 ($D=D_0$ is the central component, $C\in\{D_1,D_2\}$ the
adjacent ones).

\begin{proof}
\emph{Step 1: the function near $D^*$.} A finite subgroup of
$\mathrm{Diff}(\mathbb C,0)$ is linearizable, hence cyclic. A cyclic group
containing elements of order $2$ and $3$ and generated by them has order
six; in a linearizing coordinate $z$ on a transversal $\Sigma$ at
$p_0\in D^*$, $G=\{z\mapsto\zeta z:\zeta^6=1\}$. The holonomy group of
$D^*$ is $G$, since the loops around $P_2,P_3$ generate
$\pi_1(D^*)$. As in the proof of Lemma~\ref{Lemma:nonsingularpart},
transport along paths in $D^*$ defines, on each piece $W_i$ of the cover
$N=\bigcup_iW_i$ constructed in Step~1 of that proof (with the connected
overlaps $W_i\cap W_j$), a holomorphic function $\Psi_i$ constant on
plaques: $\Psi_i(r)=z(r')^6$, where $r'\in\Sigma$ is joined to $r$ by
transport. It does not depend on the path, because two choices differ by a
rotation of order dividing six, and $|\Psi_i|<r_\Sigma^6$, where $r_\Sigma$ is the radius of
the disc on which $z$ is defined, since $r'$ lies in that disc. Near a point of $\Delta_i\cap\Delta_j$ we
have $\Psi_i=\Psi_j$, hence $\Psi_i=\Psi_j$ on the connected set
$W_i\cap W_j$ by the identity principle, and the $\Psi_i$ glue to a
holomorphic function $\Psi$ on $N$. It is bounded, $|\Psi|<r_\Sigma^6$,
and vanishes on $D^*$.

\emph{Step 2: the corners.} Take $N_0$ to be the neighborhood of $D^*$ of
Step~1 and the cover of Remark~\ref{remark:adapted-cover}. At each corner
$q\in\{P_3,Q,P_2\}$ the holonomy along $D$ is an element of $G$, hence
periodic. As in the construction preceding Lemma~\ref{lemma:lift}, the
saddle is analytically linearizable, with first integral $F_q=x^py^n$,
$\gcd(p,n)=1$, and the coordinates of the Remark can be taken to be the
linearizing ones. The level sets of $F_q$ in $A_q$ are connected, and $F_q$
maps $A_q$ onto a disc $\{|F|<r_0\}$. Since $\Psi$ is constant on plaques,
$\Psi=g(F_q)$ on $A_q$ with $g$ holomorphic and bounded in a punctured disc;
by Riemann's theorem $g$ extends over $F=0$. Put $\Psi_q=g(F_q)$ on $B_q$.
It is holomorphic and constant on plaques, and it equals $\Psi$ on $A_q$, hence
on the connected set $N\cap B_q$ by the identity principle.

\emph{Step 3: adjacent components.} Let $C\in\{D_1,D_2\}$ and let $W_C$ be as
in Remark~\ref{remark:adapted-cover}(d). On $W_C\cap B_q$ the function
$\Psi_q$ is constant on plaques, and each plaque meets this set in a
(connected) annulus, so $\Psi_q=\Psi_C(u)$ with $\Psi_C$ holomorphic on
$\Delta_{\rho_1}$. Put $\Psi_C(u)$ on $W_C$; it agrees with $\Psi_q$ on
$W_C\cap B_q$.

\emph{Step 4: descent.} By Remark~\ref{remark:adapted-cover} the functions
$\Psi$, $\Psi_q$, $\Psi_C$ agree on all pairwise intersections of $N$, $B_q$,
$W_C$, so they glue to a bounded holomorphic function $\widehat\Psi$, constant
on plaques, on a neighborhood $\widehat N$ of the exceptional
divisor. Choose a neighborhood $U$ of $0$ with
$\pi^{-1}(U)\subset\widehat N$. Then $\widehat\Psi\circ\pi^{-1}$ is
holomorphic and bounded on $U\setminus\{0\}$, hence extends to $U$ by
Riemann's theorem, and is a first integral of $\mathcal F$. It is nonconstant,
because $\Psi$ vanishes on $D^*$ and is nonzero at points of $N$ off the
leaves through $D^*$ (where $z(r')\ne0$).
\end{proof}

\section{Solvable projective holonomy and Liouvillian integrable cusps}

\subsection{Solvable holonomy and  construction of generalized integrating factors}
In this section we shall prove the following:

\begin{proposition}
\label{proposition:generalizedfactorconstruction}
Let $\mathcal F=\mathcal F(b): \omega_b=0$ be a germ of cusp foliation at $0 \in \mathbb C^2$. Assume that 
$\mathcal F$ has a solvable projective holonomy group.
Then \(\omega_b\) admits a convergent moderate generalized
integrating factor. More precisely, there exists a closed
meromorphic \(1\)-form \(\eta\), with only simple poles, such that
\[
d\omega_b=\eta\wedge\omega_b.
\]

\end{proposition}
The construction is based on \cite[\S2.4, Remark~2.24(2), p.~49, and Proposition~2.29, pp.~50--51]{Paul}; related details can
also be found in the appendix of \cite{scarduasimpledynamics}. We
include the main steps because, in the cusp case, the geometry of the
exceptional divisor makes the construction particularly explicit.
The essential point is that
Corollary~\ref{corollary:analytic-Hk-model} makes the transverse
normalizing coordinate holomorphic. Thus the transverse vector field
and the affine datum constructed along \(D^*\) are analytic. The
extension below uses convergent local models and compares their
affine forms on collars of the punctured separatrices.
First we mention the following transverse symmetries characterization of solvability:
\begin{lemma}[{\cite[Proposition~1.6, p.~22; normal form: Proposition~1.11, p.~24]{Paul}}]
\label{Lemma:Paul}
Let $K\subset\widehat{\Diff}(\mathbb C,0)$ be a subgroup. Then:
\begin{enumerate}
\item $K$ is abelian $\Leftrightarrow$ there exists a nonzero formal vector field $\hat\xi$ in one complex variable which is $K$-invariant, i.e.,
     (a*) $g \ast \hat\xi  =  \hat\xi $\,, $\forall\, g \in K $.

\item If $K$ is nonabelian, then $K$ is solvable if and only if
there is a nonzero formal vector field \(\hat\xi\) in one variable which is
\(K\)-projectively invariant but not \(K\)-invariant, i.e.,
\[
g_*\hat\xi=c_g\hat\xi,\qquad c_g\in\mathbb C^*,
\quad g\in K,
\]
and \(c_g\ne1\) for some \(g\in K\).  In a suitable formal coordinate
\(\hat z\), this vector field has the zero-residue normal form
\[
\hat\xi=\hat z^{k+1}\frac{\partial}{\partial\hat z}.
\]

    \end{enumerate}
    \end{lemma}

\begin{definition}[Normalizing coordinates]
{\rm Let \(K\subset\mathrm{Diff}(\mathbb C,0)\) be solvable and let
\(\hat\xi\) be an invariant or projectively invariant formal vector
field as in Lemma~\ref{Lemma:Paul}.  In a suitable formal coordinate
\(\hat z\),
\[
\hat\xi=
\frac{\hat z^{k+1}}{1+a\hat z^k}
\frac{\partial}{\partial\hat z}.
\]
Such a coordinate is called a \textit{normalizing coordinate} for
\(K\).  In the solvable nonabelian case the projectively invariant
field can be chosen with zero formal residue, hence with \(a=0\).}
\end{definition}

We now apply this transverse description to the reduction of a cusp.
Let
\[
\pi:(\widetilde U,\mathscr E)\longrightarrow(U,0)
\]
be the minimal reduction of \(\mathcal F\), and let \(D\subset \mathscr E\)
be its central component. The component \(D\) is the only component
of \(\mathscr E\) whose regular part has nontrivial holonomy and whose closure
contains more than one singular point of \(\widetilde{\mathcal F}\).
The remaining components are adjacent to \(D\); after the attaching
corner is removed, their regular parts are discs without further
singularities and have trivial holonomy.

We distinguish the pullback of the defining form from a saturated
local generator of the transformed foliation. On a reduction chart
\(V_i\), write
\begin{equation}
\pi^*\omega_b=F_i\,\widetilde\omega_i,
\label{eq:exceptional-factor}
\end{equation}
where \(F_i\) contains the exceptional multiplicities and
\(\widetilde\omega_i\) is saturated. On an overlap,
\[
\widetilde\omega_i=u_{ij}\widetilde\omega_j,
\qquad
F_j=F_i u_{ij},
\]
for a holomorphic unit \(u_{ij}\). In what follows,
\(\widetilde\omega\) denotes a saturated local generator. The
associated affine forms satisfy
\[
\widetilde\eta_i
=\widetilde\eta_j+\frac{du_{ij}}{u_{ij}}.
\]
It follows that
\begin{equation}
\widehat\eta_i
:=
\widetilde\eta_i+\frac{dF_i}{F_i}
\label{eq:pullback-affine-form}
\end{equation}
is independent of the chart and is associated with the actual
pullback \(\pi^*\omega_b\).

Set
\[
D^*=D\setminus\operatorname{Sing}(\widetilde{\mathcal F})
\]
and let \(K\) be its holonomy group. In the nonabelian case,
Corollary~\ref{corollary:analytic-Hk-model} gives a holomorphic
coordinate \(z\) on a transversal in which \(K\subset H_k\). The
vector field
\[
\xi=z^{k+1}\frac{\partial}{\partial z}
\]
is \(K\)-projectively invariant. In the abelian case \(K\) is finite
and the foliation already has a holomorphic first integral; this case
will be treated separately in the proof of
Proposition~\ref{proposition:generalizedfactorconstruction}.

\begin{lemma}[Construction along the central component]
\label{Lemma:nonsingularpart}
Assume that \(K\) is solvable and nonabelian, and put
\(\Omega=\pi^*\omega_b\). There exists a closed meromorphic
\(1\)-form \(\widehat\eta\), defined in a neighborhood \(N\) of \(D^*\),
with only simple poles, all contained in \(D\), such that
\[
d\Omega=\widehat\eta\wedge\Omega .
\]
Moreover, \(\widehat\eta\) is the holonomy extension of a logarithmic
transverse affine datum: locally
\[
\widehat\eta
=
\frac{d\bigl(\Omega(\tau)\bigr)}{\Omega(\tau)},
\]
where \(\tau\) is the projective transverse symmetry obtained by
holonomy extension of \(\xi\). Its residue along \(D\) is \(k+6\). For
every local saturated generator \(\widetilde\omega\) with
\(\Omega=F\widetilde\omega\) as in \eqref{eq:exceptional-factor}, the form
\(\widetilde\eta:=\widehat\eta-dF/F\) is closed, has simple poles along
\(D\) with residue \(k+1\), and satisfies
\(d\widetilde\omega=\widetilde\eta\wedge\widetilde\omega\).
\end{lemma}

\begin{proof}
\emph{Step 0: the invariance constants.} Let
$h=h_{\lambda,\mu}\in H_k$. Then
\[
h'(z)=\lambda(1+\mu z^k)^{-1/k-1},\qquad
h(z)^{k+1}=\lambda^{k+1}z^{k+1}(1+\mu z^k)^{-(k+1)/k},
\]
so $h'(z)z^{k+1}=\lambda^{-k}h(z)^{k+1}$, that is,
$h_*\xi=\lambda^{-k}\xi$ wherever $h$ is defined. Thus
$c_h=\lambda^{-k}$ for every $h\in K$.

\emph{Step 1: a cover of $D^*$ and the local symmetries.} Let $T$ be a
tubular neighborhood of $D^*$: an open neighborhood with a smooth
retraction $p:T\to D^*$ whose fibres are discs, each with the radial
structure coming from a diffeomorphism of $T$ with a disc bundle; for
$r\in T$ write $[p(r),r]$ for the radial segment in the fibre. Cover $D^*$
by a locally finite family of strongly convex discs $\Delta_i$ (for some
Riemannian metric), so that every nonempty intersection
$\Delta_i\cap\Delta_j$ is connected. Choose flow boxes
$V_i\supset\Delta_i$ with coordinates $(u_i,t_i)$, plaques
$\{u_i=\mathrm{const}\}$, and $D\cap V_i=\{u_i=0\}$ when $\Delta_i$ meets
$D^*$ (always the case). Put
\[
W_i=\{\,r\in V_i\cap p^{-1}(\Delta_i):\ [p(r),r]\subset V_i\,\}.
\]
It is open and contains $\Delta_i$, and
$W_i\cap W_j=\{r:\ p(r)\in\Delta_i\cap\Delta_j,\ [p(r),r]\subset V_i\cap V_j\}$
is radially star-shaped over the connected set $\Delta_i\cap\Delta_j$: it is
connected and contains $\Delta_i\cap\Delta_j$.

Fix $p_0\in D^*$ and a transversal $\Sigma$ at $p_0$ with the coordinate
$z$ of Corollary~\ref{corollary:analytic-Hk-model}, on a disc where
representatives of the generators of $K$ are defined. For a path
$\gamma\subset D^*$ from $p_0$ to a point $q_i\in\Delta_i$, holonomy
transport along $\gamma$ is a biholomorphism $\varphi_\gamma$ from a
neighborhood of $p_0$ in $\Sigma$ onto a neighborhood of $q_i$ in a
transversal of $V_i$, with $\varphi_\gamma(0)=D\cap(\text{transversal})$. (After fixing $\gamma_i$,
we shrink $V_i$, and with it $W_i$, so that the transversal of $V_i$ lies in
the image of $\varphi_{\gamma_i}$; the connectedness properties of $W_i$ and
$W_i\cap W_j$ are unaffected, as they only use radial segments in $V_i\cap V_j$.)
Another path $\gamma'$ gives $\varphi_{\gamma'}=\varphi_\gamma\circ g$ with
$g\in K$, so by Step~0
\[
(\varphi_{\gamma'})_*\xi=c\,(\varphi_\gamma)_*\xi,\qquad c\in\mathbb C^*.
\]
Let $\tau_i=\rho_i(u_i)\,\partial_{u_i}$ on $W_i$, where
$\rho_i(u_i)\partial_{u_i}=(\varphi_\gamma)_*\xi$ on the transversal,
extended independently of $t_i$. As $\varphi_\gamma(0)=0$ and
$\xi=z^{k+1}\partial_z$, we get $\rho_i(u_i)=u_i^{k+1}\cdot(\text{unit})$.
Since $\Omega=F\widetilde\omega$ with $F=u_i^{5}\cdot(\text{unit})$ (the
multiplicity of $\pi^*\omega_b$ along $D$ is $5$; see the computation in
the chart $(x,y)=(t^2z,t^3z^2)$ in the proof of
Proposition~\ref{proposition:sharp-residues}) and $\widetilde\omega=a\,du_i$
with $a$ nowhere zero, we have $\Omega=A_i\,du_i$ with
$A_i=u_i^5\cdot(\text{unit})$.

\emph{Step 2: the form.} Put $g_i=\Omega(\tau_i)=A_i\rho_i$ on $W_i$ and
$\widehat\eta_i=dg_i/g_i$. Changing $\gamma$ multiplies $g_i$ by a nonzero
constant, so $\widehat\eta_i$ does not depend on $\gamma$. Let $q\in
\Delta_i\cap\Delta_j$. Near $q$ the plaques of $V_i$ and $V_j$ coincide, and
$\tau_i$, $\tau_j$ are transports of $\xi$ along paths ending at nearby
points of the same transversal. Two such paths differ by a loop in $D^*$, that
is, by an element of $K$, so by Step~0 $\tau_j=c\,\tau_i$ near $q$ for a
constant $c$, modulo vector fields tangent to the foliation, which $\Omega$
annihilates. Hence $g_j=c\,g_i$ and $\widehat\eta_j=\widehat\eta_i$ near $q$.
Since $W_i\cap W_j$ is connected, the identity principle for meromorphic
forms gives $\widehat\eta_j=\widehat\eta_i$ on all of $W_i\cap W_j$. The
$\widehat\eta_i$ therefore glue to a form $\widehat\eta$ on the
neighborhood $N=\bigcup_iW_i$ of $D^*$; no uniform size of the $W_i$ is
needed. The same argument shows that $\widehat\eta=d(\Omega(\tau))/\Omega(\tau)$
is independent of all choices.

\emph{Step 3: properties.} In $W_i$,
$\Omega=g_i\,du_i/\rho_i(u_i)$ and $du_i/\rho_i$ is closed, so
\[
d\Omega=dg_i\wedge\frac{du_i}{\rho_i}
=\frac{dg_i}{g_i}\wedge\Omega=\widehat\eta\wedge\Omega .
\]
The form $\widehat\eta$ is closed, being locally a logarithmic derivative.
Since $g_i=u_i^{k+6}\cdot(\text{unit})$,
\[
\widehat\eta=(k+6)\frac{du_i}{u_i}+\text{holomorphic},
\]
so the poles are simple, contained in $D$, with residue $k+6$ along $D$.
Finally, if $\Omega=F\widetilde\omega$, then
\[
d\widetilde\omega=d\Bigl(\frac{\Omega}{F}\Bigr)
=\frac{d\Omega}{F}-\frac{dF}{F}\wedge\widetilde\omega
=\Bigl(\widehat\eta-\frac{dF}{F}\Bigr)\wedge\widetilde\omega,
\]
the form $\widetilde\eta=\widehat\eta-dF/F$ is closed, and its residue along
$D$ is $(k+6)-5=k+1$. This is the analytic holonomy-extension construction of
\cite[\S2.4, Remark~2.24(2), p.~49, and Proposition~2.29, pp.~50--51]{Paul}.
\end{proof}

Here and below, for a chart with saturated generator \(\widetilde\omega\) and
\(\Omega=F\widetilde\omega\), \(\widetilde\eta\) denotes
\(\widehat\eta-dF/F\). We next extend it across the singular points of
\(D\). Let
\[
q\in D\cap\operatorname{Sing}(\widetilde{\mathcal F})
\]
and choose a small disc \(\Delta_q\subset D\), centered at \(q\),
and local coordinates \((x,y)\) such that
\[
D\cap U_q=\{y=0\},\qquad
\Delta_q=\{y=0,\ |x|<\varepsilon\}.
\]

All three singularities on \(D\) are reduced resonant saddles.
We distinguish them according to periodicity of their holonomy along \(D\).

If the marked holonomy is periodic, the saddle is analytically
linearizable. Otherwise its holonomy, being contained in a
convergent \(H_k\)-model, is analytically conjugate to its resonant
normal form. Indeed, in the coordinate \(w=z^{-k}\) the
holonomy \(h_q=h_{\lambda,\mu}\in H_k\) is affine, \(w\mapsto\lambda^{-k}w+\lambda^{-k}\mu\),
and \(\lambda^6=1\) because \(h_q'(0)\) lies in the image of the derivative
homomorphism of \(G\). If \(\lambda^{-k}\neq1\), the affine map has a fixed
point and is conjugate by an analytic translation in \(w\) to a rotation of
finite order, so \(h_q\) is periodic. Hence, if \(h_q\) is not periodic,
\(\lambda^{-k}=1\) and \(\mu\neq0\), and \(h_q=R_\lambda\circ\varphi\), where
\(R_\lambda(z)=\lambda z\) is a rotation of finite order commuting with the
flow of \(\xi\) (because \((R_\lambda)_*\xi=\lambda^{-k}\xi=\xi\)) and
\(\varphi\) is the time-one map of the holomorphic vector field
\(-(\mu/k)\,z^{k+1}\partial_z\). This is the formal normal form of \(h_q\), so
no sectorial gluing invariants appear. The marked-separatrix classification of
Martinet--Ramis
\cite[Chap.~II, Proposition~2.1, p.~595; \S3, pp.~597--598]{MartinetRamis1983} therefore identifies the saddle
analytically, up to a unit, with a convergent resonant model.
Its non-linearizable model can be written
\[
\omega_N=p y\bigl(1+(\varkappa-1)v^\ell\bigr)\,dx
       +n x\bigl(1+\varkappa v^\ell\bigr)\,dy,
\qquad v=x^p y^n,\quad \ell\geq1,
\]
where \(p,n\) are coprime positive integers and \(\varkappa\in\mathbb C\). The form
\[
\eta_N=(1+p\ell)\frac{dx}{x}
       +(1+n\ell)\frac{dy}{y}
\]
is closed and satisfies \(d\omega_N=\eta_N\wedge\omega_N\):
indeed, \(\omega_N/(xyv^\ell)\) is closed.
For the linear model use
\(\eta_N=dx/x+dy/y\).

If \(\Phi_q^*\omega_N=a\widetilde\omega\), with \(a\) a
holomorphic unit, then
\[
\eta_q^0=\Phi_q^*\eta_N-\frac{da}{a}
\]
is a convergent logarithmic affine form for
\(\widetilde\omega\). We compare it with the form already
constructed along \(D^*\), on a collar
\[
A_q=\{\varepsilon'<|x|<\varepsilon,\ |y|<\delta\}
\]
of the punctured marked separatrix \(\{y=0\}\).
Their difference
\[
\vartheta=\widetilde\eta-\eta_q^0
\]
is closed, because both forms are. Both satisfy
\(d\widetilde\omega=\eta\wedge\widetilde\omega\), so
\(\vartheta\wedge\widetilde\omega=0\): the form \(\vartheta\) vanishes on
the tangent direction of the foliation. In a flow box with leaves
\(u=\mathrm{const}\), a closed form vanishing on the leaves is
\(\upsilon(u)\,du\), so \(\vartheta\) is constant along plaques and is determined
by its restriction to a transversal. On \(A_q\) both forms have at most a
simple pole along \(y=0\), so the restriction of \(\vartheta\) to the
transversal \(\{x=x_0\}\) is a meromorphic differential
\(\varpi(z)\,dz\), \(z=y\), with at most a simple pole at \(0\). Constancy along
plaques means that \(\varpi(z)\,dz\) is invariant under the holonomy \(h_q\) of
the loop \(|x|=\mathrm{const}\) of the collar, a germ belonging to \(G\).

In the nonperiodic case the derivative of \(h_q\) is a sixth root of
unity (it lies in the image of the derivative homomorphism of \(G\)), so
\(h=h_q^6\) is tangent to the identity and is not the identity. The form
\(\varpi(z)\,dz\) is invariant under \(h\), and \(h\) has the form
\[
h(z)=z+c_0 z^{r+1}+\cdots,\qquad c_0\ne0,\quad r\geq1.
\]
There is no nonzero invariant meromorphic differential with at most
a simple pole. Indeed, if its first Laurent term is
\(\varpi_jz^j\,dz\), with \(j\geq-1\), the first nonzero term of
\(h^*(\varpi(z)\,dz)-\varpi(z)\,dz\) is
\[
c_0 \varpi_j(j+r+1)z^{j+r}\,dz\ne0.
\]
Hence \(\vartheta=0\) on the collar, so \(\eta_q^0\) gives the
required extension of the original affine form.

In the periodic case use linearizing coordinates, in which
\(\widetilde\omega\) is a unit multiple of
\(p y\,dx+n x\,dy=dF/(x^{p-1}y^{n-1})\) for the first integral
\(F=x^p y^n\), and take the collar in these coordinates. The level sets
\(\{F=s\}\cap A_q\) are connected: the holonomy of the loop
\(|x|=\mathrm{const}\) is the rotation \(y\mapsto e^{-2\pi i p/n}y\), which
permutes the \(n\) branches of \(y=(s/x^p)^{1/n}\) transitively because
\(\gcd(p,n)=1\). The map \(F\) sends \(A_q\) onto the disc
\(\{|F|<r_0\}\), \(r_0=\varepsilon^p\delta^n\). A closed form vanishing on
the leaves is constant on these connected level sets, so
\(\vartheta=\psi(F)\,dF\) with \(\psi\) holomorphic in
\(0<|F|<r_0\). Restricting to \(\{x=x_0\}\) gives
\(\psi(x_0^py^n)\,n\,x_0^py^{n-1}\,dy\), which has at most a simple pole in
\(y\); hence \(\psi\) has at most a simple pole at \(F=0\) and
\[
\vartheta=\left(\frac{c_1}{F}+A(F)\right)dF,
\qquad A\ \text{holomorphic in }|F|<r_0 .
\]
This is a closed meromorphic form on the whole bidisc
\(\{|x|<\varepsilon,\ |y|<\delta\}\), where \(|F|<r_0\); it is proportional
to \(\widetilde\omega\) and has simple poles only along the axes, because
\(dF/F=p\,dx/x+n\,dy/y\). Hence
\(\widetilde\eta:=\eta_q^0+\bigl(c_1/F+A(F)\bigr)dF\) is a closed
meromorphic form near \(q\), satisfies
\(d\widetilde\omega=\widetilde\eta\wedge\widetilde\omega\), has simple poles
along invariant curves, and coincides with the form already constructed on
\(A_q\). This extends \(\widetilde\eta\) across \(q\) in this case as well.

The same argument applies at the singular point where the strict
transform of the cusp meets \(D\). We have therefore constructed
\(\widetilde\eta\) in a neighborhood of the complete central
component. At every attaching corner of an adjacent component the
form is already defined. The complement of that corner in the
adjacent component is a disc, contains no further singularity, and
has trivial holonomy. Holonomy extension therefore propagates
\(\widetilde\eta\) uniquely along that component. Repeating this for
the adjacent components gives the following result.

\begin{lemma}[Extension over the exceptional divisor]
\label{lemma:lift}
The saturated local generators \(\widetilde\omega_i\) admit
convergent closed meromorphic affine forms
\(\widetilde\eta_i\), defined in a neighborhood of the complete
exceptional divisor \(\mathscr E\), such that
\[
d\widetilde\omega_i
=\widetilde\eta_i\wedge\widetilde\omega_i,
\qquad
\widetilde\eta_i
=\widetilde\eta_j+\frac{du_{ij}}{u_{ij}}.
\]
All their poles are simple and are contained in invariant curves.
Moreover, the corrected forms
\[
\widehat\eta_i
=\widetilde\eta_i+\frac{dF_i}{F_i}
\]
glue to a closed meromorphic \(1\)-form \(\widehat\eta\) satisfying
\[
d(\pi^*\omega_b)=\widehat\eta\wedge\pi^*\omega_b.
\]
\end{lemma}

\begin{proof}
We construct \(\widehat\eta\) directly and define
\(\widetilde\eta_i:=\widehat\eta-dF_i/F_i\) afterwards.

\emph{Step 1: along $D^*$.} By Lemma~\ref{Lemma:nonsingularpart},
\(\widetilde\eta\) is defined on a neighborhood \(N\) of \(D^*\). Since
\(F_i\widetilde\omega_i=\pi^*\omega_b\), the form
\(\widehat\eta=\widetilde\eta_i+dF_i/F_i=d\bigl((\pi^*\omega_b)(\tau)\bigr)/
(\pi^*\omega_b)(\tau)\) does not depend on the chart \(i\) and is closed.

\emph{Step 2: at the three corners.} Take $N_0$ to be the neighborhood of
$D^*$ of Lemma~\ref{Lemma:nonsingularpart} and the cover of
Remark~\ref{remark:adapted-cover}. The construction before this lemma gives,
for each \(q\in\{P_3,Q,P_2\}\), a closed meromorphic form
\(\widetilde\eta_q\) on \(B_q\) with
\(d\widetilde\omega=\widetilde\eta_q\wedge\widetilde\omega\), simple poles
along invariant curves, and \(\widetilde\eta_q=\widetilde\eta\) on the collar
\(A_q\subset N\cap B_q\). Put
\(\widehat\eta_q=\widetilde\eta_q+dF_i/F_i\) on \(B_q\) (chart \(i\)
containing \(B_q\)). Then \(\widehat\eta_q=\widehat\eta\) on \(A_q\), hence on
the connected set \(N\cap B_q\) by the identity principle.

\emph{Step 3: adjacent components.} Let \(C\in\{D_1,D_2\}\) and let \(W_C\) be
as in Remark~\ref{remark:adapted-cover}(d), with \(\Omega=a'\,du\) there. On
\(W_C\cap B_q\) the closed form \(\widehat\eta_q-d\log a'\) satisfies
\((\widehat\eta_q-d\log a')\wedge\Omega=0\), since
\(d\Omega=d\log a'\wedge\Omega\) in the product coordinates and
\(d\Omega=\widehat\eta_q\wedge\Omega\). It is therefore constant along
plaques; each plaque meets \(W_C\cap B_q\) in a connected annulus, so it
equals \(\psi(u)\,du\) with \(\psi\) meromorphic on \(\Delta_{\rho_1}\) and at
most a simple pole at \(u=0\). Put \(\widehat\eta_C=d\log a'+\psi(u)\,du\) on
\(W_C\). It is closed, satisfies \(d\Omega=\widehat\eta_C\wedge\Omega\), has
simple poles only along \(C\), and equals \(\widehat\eta_q\) on
\(W_C\cap B_q\).

\emph{Step 4: gluing.} By Remark~\ref{remark:adapted-cover}, the pieces
\(N\), \(B_q\), \(W_C\) cover a neighborhood of \(\mathscr E\), and their only
nonempty pairwise intersections are \(N\cap B_q\) and \(W_C\cap B_q\), where
the forms \(\widehat\eta\), \(\widehat\eta_q\), \(\widehat\eta_C\) agree by
Steps~2 and~3. They therefore glue to a closed meromorphic form
\(\widehat\eta\) near \(\mathscr E\).

\emph{Step 5: equations.} Differentiating
\(\pi^*\omega_b=F_i\widetilde\omega_i\) gives
\(dF_i\wedge\widetilde\omega_i+F_i\,d\widetilde\omega_i
=\widehat\eta\wedge F_i\widetilde\omega_i\), that is,
\[
d\widetilde\omega_i=\widetilde\eta_i\wedge\widetilde\omega_i,
\qquad \widetilde\eta_i=\widehat\eta-\frac{dF_i}{F_i},
\]
and \(d(\pi^*\omega_b)=\widehat\eta\wedge\pi^*\omega_b\). The relation
\(\widetilde\omega_i=u_{ij}\widetilde\omega_j\), \(F_j=F_iu_{ij}\) gives
\(\widetilde\eta_i=\widetilde\eta_j+du_{ij}/u_{ij}\). The poles of
\(\widetilde\eta_i\) are simple and lie on invariant curves by Steps 1--3,
and the same holds for \(\widehat\eta\) since \(dF_i/F_i\) is
logarithmic.
\end{proof}

\begin{proof}[Proof of Proposition~\ref{proposition:generalizedfactorconstruction}]
Let \(G=\langle h_2,h_3\rangle\) be the projective holonomy group. If
\(G\) is abelian, then it is finite because \(h_2\) and \(h_3\) have
orders \(2\) and \(3\). Lemma~\ref{lemma:finite-holonomy} gives a holomorphic first
integral, and Lemma~\ref{lemma:reduced-first-integral} a reduced
holomorphic first integral \(F\). Thus
\[
\omega_b=v\,dF,\qquad v\in\mathcal O_2^*,
\]
and
\[
\eta=\frac{dv}{v}
\]
is a holomorphic generalized integrating factor.

Assume that \(G\) is solvable and nonabelian.
Corollary~\ref{corollary:analytic-Hk-model} gives a holomorphic
conjugacy of \(G\) with a subgroup of \(H_k\). The construction in
Lemma~\ref{Lemma:nonsingularpart} and the extension summarized in
Lemma~\ref{lemma:lift} produce convergent logarithmic affine forms
for the saturated local generators. After adding the exceptional
corrections \(dF_i/F_i\), they give a single closed meromorphic form
\(\widehat\eta\) in a neighborhood of the complete exceptional
divisor satisfying
\[
d(\pi^*\omega_b)=\widehat\eta\wedge\pi^*\omega_b.
\]

Since \(\pi\) is biholomorphic away from \(\mathscr E\),
\(\widehat\eta\) defines a meromorphic \(1\)-form \(\eta\) on
\(U\setminus\{0\}\). By Lemma~\ref{Lemma:nonsingularpart}, Lemma~\ref{lemma:lift}
and Remark~\ref{remark:adapted-cover}, the poles of \(\widehat\eta\) near
\(\mathscr E\) are simple and lie on the invariant curves \(D\), \(D_1\),
\(D_2\) and the strict transform \(\widetilde\Gamma\) of \(\Gamma\); hence
the poles of \(\eta\) on \(U\setminus\{0\}\) are simple and lie on
\(\Gamma\setminus\{0\}\). Thus \((y^2+x^3)\,\eta\) is holomorphic on
\(U\setminus\{0\}\) and extends holomorphically to \(U\) by Hartogs'
theorem. Therefore \(\eta\) is a meromorphic \(1\)-form germ and
\[
d\eta=0,\qquad
d\omega_b=\eta\wedge\omega_b.
\]

The polar divisor of \(\eta\) is invariant by the foliation. Since
\(\Gamma=\{y^2+x^3=0\}\) is the unique separatrix, every polar
component is contained in \(\Gamma\). The order of the pole along
this irreducible curve is determined at a generic smooth point,
where \(\pi\) is an isomorphism and \(\widehat\eta\) is
logarithmic. Hence the pole has order at most one and \(\eta\) is
moderate.
\end{proof} 

\subsection{Holonomy characterization}
\begin{proposition}[Holonomy characterization of Liouvillian cusps]
\label{proposition:liouvillian-moderate}
Let
\[
\mathcal{F}(b): d(y^2 + x^3) + b(x,y)(3y dx - 2x dy) = 0
\]
be a germ of cusp singularity at \( 0 \in \mathbb{C}^2 \) with \( b(x,y)\in \mathfrak m_2 \subset \mathcal O_2 \).
The following conditions are equivalent:
\begin{enumerate}
\item \(\mathcal F(b)\) admits a nonconstant Liouvillian first integral.
\item $\mathcal F(b)$ has a solvable projective holonomy.
\item  \(\omega_b\) admits a
moderate generalized integrating factor.
\end{enumerate}
\end{proposition}
\begin{proof}
We prove the cyclic chain
\[
{\rm(1)}\Longrightarrow{\rm(2)}
\Longrightarrow{\rm(3)}
\Longrightarrow{\rm(1)}.
\]

Assume first that \(\mathcal F(b)\) admits a Liouvillian first
integral. By the transverse Galoisian criterion of
\cite{Nicolau-Paul,Paul}, its projective holonomy group
\[
G=\langle h_2,h_3\rangle\subset\operatorname{Diff}(\mathbb C,0)
\]
is solvable (see also \cite[Theorem~2.13]{scarduaprojective}). This
proves \({\rm(1)}\Rightarrow{\rm(2)}\).

Assume now that \(G\) is solvable. Proposition
\ref{proposition:generalizedfactorconstruction} gives a convergent
moderate generalized integrating factor for \(\omega_b\). This
proves \({\rm(2)}\Rightarrow{\rm(3)}\).

Finally, assume \({\rm(3)}\). On a simply connected open set
avoiding the polar divisor of \(\eta\), choose a primitive
\(G_\eta\) with \(dG_\eta=\eta\), and put
\[
\Omega=e^{-G_\eta}\omega_b.
\]
Then
\[
d\Omega
=e^{-G_\eta}\bigl(d\omega_b-\eta\wedge\omega_b\bigr)=0.
\]
Therefore \(\Omega=dF\) locally for some nonconstant function
\[
F=\int e^{-G_\eta}\omega_b
  =\int\frac{\omega_b}{\exp(\int\eta)}.
\]
This function is obtained by exponentiation and quadrature over the
meromorphic function field, and is therefore Liouvillian. Moreover,
\(\omega_b\wedge dF=0\), so \(F\) is a first integral of
\(\mathcal F(b)\). This proves
\({\rm(3)}\Rightarrow{\rm(1)}\) and completes the proof.
\end{proof}

Now we pass to describe the moderate generalized integrating factor.

\begin{lemma} If $\eta$ is a generalized integrating factor for a holomorphic $\omega$ with isolated singularities, then the polar set $(\eta)_\infty$ is invariant by the foliation $\omega = 0$.
\end{lemma}
\begin{proof}
The proof is found in \cite{CamachoScardua2015}.
\end{proof}

\begin{lemma}[Logarithmic decomposition]
\label{lemma:logarithmic-decomposition}
Let \(f\in\mathcal O_2\) be irreducible, and let \(\eta\) be a
closed meromorphic \(1\)-form germ whose polar divisor is contained
in \(\{f=0\}\) and whose pole along this divisor has order at most
one.  Then there exist a constant \(\alpha\in\mathbb C\) and a
holomorphic germ \(\phi\in\mathcal O_2\) such that
\[
\eta=\alpha\frac{df}{f}+d\phi.
\]
\end{lemma}

\begin{proof}
On the smooth locus of the irreducible divisor, closedness makes
the residue constant. Subtracting $\alpha\,df/f$ therefore gives
a holomorphic closed form off the origin. Its coefficients extend
by Hartogs' theorem, and the holomorphic Poincar\'e lemma gives
$d\phi$.
\end{proof}

The preceding lemmas give the following normal form.
\begin{proposition}[Normal form of a moderate generalized integrating factor]
\label{proposition:Liouvillianfirst}
For $b\in\mathfrak m_2$, every moderate generalized integrating
factor of $\omega_b$ is $\eta=\alpha\,df/f+d\phi$, with
$\alpha\in\mathbb C$ and $\phi\in\mathcal O_2$. Such a form is
an integrating factor precisely when
\[
X_b(\phi)=(6\alpha-5)b-E(b).
\]
Equivalently, for $\psi=e^{-\phi}$ and $N=6\alpha-5$,
$(E-N)(\psi b)=H(\psi)$. In that case
$d(\psi f^{-\alpha}\omega_b)=0$.
\end{proposition}

\begin{proof}
The polar divisor is invariant, hence contained in the unique
separatrix. Lemma~\ref{lemma:logarithmic-decomposition} gives
$\eta=\alpha\,df/f+d\phi$. With $\theta=3y\,dx-2x\,dy$, we have
\[
d\omega_b=-(E(b)+5b)\,dx\wedge dy,\qquad
\eta\wedge\omega_b=(-6\alpha b+H(\phi)-bE(\phi))\,dx\wedge dy.
\]
Their equality is exactly
\begin{equation}
E(b)+(5-6\alpha-E(\phi))b+H(\phi)=0.
\label{eq:moderate-factor}
\end{equation}
Multiplying by $\psi=e^{-\phi}$ gives
$(E-N)(\psi b)=H(\psi)$, with $N=6\alpha-5$. All steps are
reversible, and the product rule gives
$d(e^{-\phi}f^{-\alpha}\omega_b)=0$. Its primitive is nonconstant
because this form is nonzero off the separatrix.
\end{proof}

The explicit computation of the first integral in
Proposition~\ref{proposition:Liouvillianfirst} is discussed in
Remark~\ref{remark:explicit-liouvillian-primitive} below.

\begin{remark}[Explicit primitives]
\label{remark:explicit-liouvillian-primitive}
Put $\psi=e^{-\phi}$, $u=\psi b$, $N=6\alpha-5$, and $M=N-1$.
A Liouvillian first integral is a primitive of
$\psi f^{-\alpha}\omega_b$ on a domain with fixed branches.
For any holomorphic $Q$,
\[
dQ=\frac{E(Q)}{6f}\,df+\frac{H(Q)}{6f}\,\theta,
\qquad \theta=3y\,dx-2x\,dy.\tag{*}
\]
In a compatible synthesis, set
$Q=\sum_{m\in\mathcal S,\,m\ne M}\psi_m/(m-M)$.
If $M\notin\mathcal S$, omit the exclusion. The series converges
by the divisor estimate in Lemma~\ref{lemma:general-synthesis}.
For $N\in\mathcal S$, put $P=u_N\in\mathcal P_N$; otherwise put
$P=0$. When $M=6j$ and $\psi_M=cf^j$, the identity above gives
\[
\psi f^{-\alpha}\omega_b
=d\bigl(6f^{1-\alpha}Q+c\log f\bigr)+f^{-\alpha}P\theta.
\]
Set $c=0$ when that resonant component is absent. The last summand
is closed, since $E(P)=NP$, and requires at most one further
quadrature. In the nonresonant case $P=0$.
\end{remark}

\subsection{The cohomological obstruction}
\begin{lemma}[Cohomological obstruction]
\label{lemma:cohomological-obstruction}
Let $X$ have an isolated zero at the origin and $R\in\mathcal O_2$.
For a ball $U$ on which the data are defined, the class
$\delta_X(R)\in H^1(U^*,\mathcal K_X)$ vanishes if and only if
$X(\phi)=R$ has a solution in $\mathcal O(U)$. Germ solvability
is equivalent to vanishing after restriction to a smaller ball.
\end{lemma}
\begin{proof}
The exact sequence in Section~\ref{subsec:local-primitives} gives
$\delta_X(R)=0$ precisely when a holomorphic solution exists on
$U^*$. Hartogs' theorem extends that solution across the origin;
the equation extends by the identity principle.
\end{proof}
For $X=X_b$, its zeros satisfy $x=-b^2$, $y=-b^3$. The map
$(x,y)\mapsto(-b^2,-b^3)$ has derivative zero at the origin, so
$X_b$ has an isolated zero. Consequently
\begin{equation}
\delta_{X_b}(R_{b,\alpha})=0\text{ after shrinking }U
\quad\Longleftrightarrow\quad
X_b(\phi)=R_{b,\alpha}\text{ has a holomorphic germ solution}.
\label{eq:cohomological-equivalence}
\end{equation}

\subsection{Characterization of Liouvillian cusps: Proof of Theorem~A}

\begin{proof}[Proof of Theorem~A]
The equivalence between {\rm(2)} and {\rm(3)} follows from
Lemma~\ref{lemma:cohomological-obstruction}. The equivalence between
{\rm(2)} and {\rm(4)} follows from
Proposition~\ref{proposition:Liouvillianfirst}.

If {\rm(4)} holds, the same proposition gives
\[
d\left(e^{-\phi}f^{-\alpha}\omega_b\right)=0,
\]
and integration gives a Liouvillian first integral. Hence {\rm(4)}
implies {\rm(1)}.

Conversely, assume that \(\mathcal F(b)\) admits a Liouvillian first
integral. By
Proposition~\ref{proposition:liouvillian-moderate}, \(\omega_b\)
admits a moderate generalized integrating factor. Invariance of its
polar divisor and uniqueness of the separatrix, together with
Lemma~\ref{lemma:logarithmic-decomposition}, show that it has the
form
\[
\eta=\alpha\frac{df}{f}+d\phi.
\]
Thus {\rm(4)} holds. Finally, the equivalence of {\rm(2)} and
{\rm(5)} follows from
Proposition~\ref{proposition:projective-holonomy-obstruction},
proved below.
\end{proof}

\subsection{The case of holomorphic first integral}
\begin{lemma}[Reduced holomorphic first integral]
\label{lemma:reduced-first-integral}
Let \(\omega\) be a holomorphic \(1\)-form germ with an isolated
singularity at the origin, defining a non-dicritical foliation with
a unique irreducible separatrix \(\Gamma=\{f=0\}\).  If the
foliation admits a nonconstant holomorphic first integral, then it
admits a reduced holomorphic first integral \(F\) such that
\[
\omega=u\,dF
\]
for some holomorphic unit \(u\in\mathcal O_2^*\).
\end{lemma}

\begin{proof}
Subtracting a constant, suppose that the given first integral
\(\Psi\) satisfies \(\Psi(0)=0\).  Every irreducible component of
\(\{\Psi=0\}\) is invariant by the foliation and is therefore a
separatrix.  By uniqueness and irreducibility of \(\Gamma\), we have
\[
\Psi=v f^m
\]
for some \(m\geq1\) and some unit \(v\in\mathcal O_2^*\).  After
shrinking the neighborhood, choose a holomorphic \(m\)-th root
\(v^{1/m}\) and put
\[
F=v^{1/m}f.
\]
Then \(\Psi=F^m\), so \(F\) is also a first integral and is reduced.

The saturated \(1\)-forms \(\omega\) and \(dF\) define the same
codimension-one foliation.  Hence they are proportional by a
meromorphic germ.  Because \(F\) is reduced, \(dF\) has no common
divisorial factor; because \(\omega\) has an isolated singularity,
neither does \(\omega\).  The proportionality factor and its inverse
are therefore holomorphic.  Thus it is a unit \(u\), and
\(\omega=u\,dF\).
\end{proof}

\begin{corollary}[Holomorphic integrability]
\label{corollary:holomorphic-integrability}
Under the hypotheses of
Theorem~\ref{theorem:cohomological-characterization}, the foliation
\(\mathcal F(b)\) admits a holomorphic first integral if and only if
the equivalent conditions in that theorem can be satisfied with
\(\alpha=0\). Equivalently,
\[
\delta_{X_b}(R_{b,0})=0,
\]
or, explicitly, the equation
\[
X_b(\phi)=-5b-E(b)
\]
admits a holomorphic solution \(\phi\in\mathcal O_2\).
\end{corollary}

\begin{proof}
If the equation is solvable with \(\alpha=0\), then
\[
d\left(e^{-\phi}\omega_b\right)=0.
\]
The holomorphic Poincar\'e lemma gives a holomorphic germ \(F\) such
that
\[
e^{-\phi}\omega_b=dF.
\]
Thus \(F\) is a holomorphic first integral.

Conversely, if \(\mathcal F(b)\) admits a holomorphic first integral,
Lemma~\ref{lemma:reduced-first-integral} allows us to write
\[
\omega_b=u\,dF
\]
for a holomorphic unit \(u\). Taking
\[
\phi=\log u
\]
gives
\[
d\omega_b=d\phi\wedge\omega_b,
\]
which is condition {\rm(4)} of
Theorem~\ref{theorem:cohomological-characterization} with
\(\alpha=0\).
\end{proof}

\begin{remark}
The condition in
Corollary~\ref{corollary:holomorphic-integrability} is existential:
a holomorphically integrable foliation may also admit generalized
integrating factors with nonzero residue. For example, if
\(\omega=df\), then
\[
\eta_\alpha=\alpha\frac{df}{f}
\]
is a generalized integrating factor for every
\(\alpha\in\mathbb C\).
\end{remark}

\section{Holonomy detection of the analytic obstruction}
\label{section:holonomy-detection}
Let $\pi:(\widetilde V,\mathscr E)\to(V,0)$ be the cusp reduction,
$D_0^*=D_0\setminus\operatorname{Sing}(\widetilde{\mathcal F})$,
and $\Sigma$ a transversal centered at $q\in D_0^*$.
Put $\Pi=\pi_1(D_0^*,q)$ and let
$\rho:\Pi\to\operatorname{Diff}(\Sigma,0)$ be the holonomy
representation. We use the composition convention that
$\gamma\delta$ first traverses $\delta$, then $\gamma$.

\subsection{The additive cocycle}
\label{definition:additive-leafwise-integral}
If $X$ is a nonvanishing local generator, write $\tau_X(X)=1$
for the intrinsic leafwise time form and set $\beta_{X,R}=R\tau_X$.
The equation $X(\phi)=R$ is $d_{\mathcal F}\phi=\beta_{X,R}$.
Replacing $X,R$ by $aX,aR$ leaves this form unchanged.
On a reduction chart with $\pi^*X=\kappa Y$, the transformed
equation is $Y(\widetilde\phi)=\widetilde R$, where
$\widetilde R=(R\circ\pi)/\kappa$, and its leafwise form is
the pullback of $\beta_{X,R}$.

Suppose that these transformed right-hand sides are holomorphic
near the divisor. For $\gamma\in\Pi$, integrate this leafwise form
along the lifts $\gamma_z$ of a divisor loop:
\[
P_\gamma(z)=\int_{\gamma_z}\beta_{Y,\widetilde R}.
\]
This is a holomorphic germ at $z=0$. Along the regular divisor,
local flow boxes identify $Y$ with a nonvanishing tangent generator,
so integration and its dependence on $z$ are holomorphic also at
that center. Homotopies of divisor paths preserve the integral (the lifts of
homotopic loops end at the same point of the leaf, since homotopic loops
have the same holonomy):
locally $\beta_{Y,\widetilde R}$ has a leafwise primitive, and its
integral around a sufficiently small homotopy rectangle is zero.
Subdivision of a compact homotopy into finitely many such rectangles
proves invariance after shrinking the transversal. Thus $P_\gamma$
depends on the divisor-loop class, even if different such classes
have identical holonomy.

With the right action $a\cdot\gamma=a\circ\rho(\gamma)$, additivity gives
\begin{equation}
P_{\gamma\delta}=P_\gamma\circ\rho(\delta)+P_\delta.
\label{eq:additive-cocycle}
\end{equation}
Hence $[P]\in H^1(\Pi,\mathcal O_{\Sigma,0})$. Only germ domains
are required: each path or compact homotopy uses finitely many flow
boxes. To glue on a compact core of $D_0^*$, fix finitely many charts
and two fundamental loops, and shrink to a common transverse disc
for this finite collection. The cocycle identity then handles their
compositions as germs.

\subsection{Saturation of a cusp transversal}

We first record the geometric reason why a transversal to the
principal component of the exceptional divisor controls all nonseparatrix leaves. We use the
saddle-saturation lemma of Ilyashenko and Yakovenko
\cite[\S11D, Lemma~11.14, p.~186]{IlyashenkoYakovenko2008}: for a reduced saddle
normalized as \(dy/dx=(y/x)(\lambda+a(x,y))\), \(a(0,0)=0\), with \(\operatorname{Re}\lambda<0\), the saturation of a small disc
transverse to one separatrix contains a neighborhood of the
singularity with the other separatrix removed.

\begin{lemma}[Saturation in nested representatives]
\label{lemma:complete-cusp-transversal}
Let \(\pi:(\widetilde V,\mathscr E)\to(V,0)\) be the reduction of a
cusp-type foliation, and let \(D_0\) be the principal component.
Given a sufficiently small disc \(\Sigma\) transverse to \(D_0\)
at a regular point, its saturation in \(\widetilde V\) contains
\[
\pi^{-1}(U\setminus\Gamma)
\]
for some neighborhood \(U\Subset V\) of the origin. The same
assertion holds for every smaller transverse disc, with a possibly
smaller \(U\). The connecting paths are required to remain in
\(\widetilde V\), not in \(\pi^{-1}(U)\).
\end{lemma}
\begin{proof}
Flow boxes along the regular part of \(D_0\) propagate the
saturation of the transverse disc. At a corner, the saddle-saturation
lemma propagates it through a neighborhood of the corner with the
other invariant axis omitted; it then reaches a transversal to the
adjacent component. Its regular part is a disc and has no further
singularity, so flow boxes propagate the saturation along it. At the
central saddle the same argument omits only the strict transform
\(\widetilde\Gamma\). Compactness of the exceptional divisor and
the finite reduction give a neighborhood of that divisor, off
\(\mathscr E\cup\widetilde\Gamma\), contained in the saturation. Properness
of \(\pi\) gives a smaller \(U\) as asserted. All constructions
are made in the fixed larger representative \(\widetilde V\).
This lemma is used in the proof of
Proposition~\ref{proposition:closed-leaf-solvable}.
\end{proof}

\begin{remark}[Relation with incompressibility and monodromy]
The incompressibility of leaves and the monodromy framework for
singular foliation germs are developed by Mar\'in and Mattei
\cite{MarinMattei2008,MarinMattei2012}, under their respective
hypotheses. The comparison with additive holonomy used here is obtained by
constructing a primitive near the exceptional divisor and extending
it across the saddles.
\end{remark}

\subsection{Extension of leafwise primitives}
At each reduced saddle the two invariant separatrices can be
straightened to the coordinate axes. The following lemma extends
the particular primitive constructed near a punctured separatrix.

\begin{lemma}[Extension of a primitive from a saddle collar]
\label{lemma:central-saddle-extension}
Let
\[
Y=x a(x,y)\frac{\partial}{\partial x}
 +y c(x,y)\frac{\partial}{\partial y},
\qquad a(0)c(0)\ne0,\qquad \frac{c(0)}{a(0)}<0,
\]
be a reduced saddle with its invariant axes straightened. Let
\(R\) be holomorphic with \(R(0)=0\). A single-valued holomorphic
solution of \(Y(\psi)=R\) on a collar
\[
\{\varepsilon'<|x|<\varepsilon,\ |y|<\delta\}
\]
extends, after shrinking, to a holomorphic solution near the origin.
\end{lemma}
\begin{proof}
Choose the bidisc so that \(|a|\) is bounded below and
\(\operatorname{Re}(c/a)\leq-\nu<0\). From a point
\((x_0,y_0)\) with \(0<|x_0|<\rho\) and small \(|y_0|\),
lift the outward radial path
\[
x(s)=x_0e^s,\qquad 0\leq s\leq T=\log(\rho/|x_0|),
\]
where \(\varepsilon'<\rho<\varepsilon\). Its lift solves
\[
\frac{dy}{ds}=y\frac{c(x(s),y)}{a(x(s),y)},
\qquad |y(s)|\leq|y_0|e^{-\nu s}.
\]
Thus the lift remains in the bidisc and reaches the collar. Continue
\(\psi\) back along it by
\[
\psi(x_0,y_0)=\psi(x(T),y(T))
 -\int_0^T\frac{R(x(s),y(s))}{a(x(s),y(s))}\,ds.
\]
Choose $0<\delta_0<\delta$ so that the closed transverse disc
lies inside the domain of the collar solution. The contraction
estimate gives the construction on the uniform punctured bidisc
$0<|x_0|<\rho$, $|y_0|<\delta_0$.
To verify holomorphy, fix an initial point and freeze its endpoint
time at $T_0=\log(\rho/|x_0|)$. For nearby initial points the
endpoint at this fixed time still lies in the collar. Holomorphic
dependence of the flow and its integral on initial conditions
makes the fixed-time expression holomorphic. It agrees with the
variable-time expression above: the short segment between the two
endpoint times stays in the collar, where $Y(\psi)=R$.
The same identity, with a short initial flow segment, shows that
the continued function satisfies $Y(\psi)=R$ and agrees with the
original solution on their common collar.
Finally, the radial scaling $x_0e^s$ and its endpoint time use no
choice of argument or logarithm branch. Uniqueness of the lifted
ordinary differential equation and single-valuedness of the
original collar solution make the displayed formula single-valued.
Thus its local holomorphic descriptions glue on the entire
punctured bidisc.

Because \(R(0)=0\), there is a constant \(C\) such that
\(|R/a|\leq C(|x|+|y|)\). Therefore
\[
\left|\int_0^T\frac{R}{a}\,ds\right|
\leq C\left(\rho+\frac{|y_0|}{\nu}\right).
\]
The endpoint values on \(|x|=\rho\) are uniformly bounded on a
smaller closed transverse disc. Thus the continued solution is
bounded on the punctured bidisc. The removable-singularity theorem
extends it across \(x=0\); the equation then holds by the identity
principle. This proves extension of the particular solution,
including any holomorphic first-integral summand it may contain.
\end{proof}

\begin{remark}
The argument is an additive version of the radial saddle-extension
method used in \cite[Chap.~II, Lemma~2.2, p.~596]{MartinetRamis1983}.
Related relative-exactness criteria involving bounded leafwise integrals
and asymptotic periods are given in \cite{BerthierLoray1997}.
\end{remark}

\begin{lemma}[Holomorphic transformed right-hand sides]
\label{lemma:transformed-right-hand-side}
For \(X_b=H-bE\) and \(R_{b,\alpha}=(6\alpha-5)b-E(b)\),
the transformed equation has a holomorphic right-hand side near
the exceptional divisor, when written with a saturated local
vector field. This right-hand side vanishes at every reduced
singularity.
\end{lemma}
\begin{proof}
The two charts of the last blow-up covering the principal component
have maps
\[
(x,y)=(t^2z,t^3z^2),\qquad
(x,y)=(s^2w,s^3w).
\]
Write \(B=b\circ\pi\) in either chart. Direct transformation gives
\[
\pi^*X_b=tY_1,\qquad
Y_1=\bigl[t(3+4z)-B\bigr]\partial_t
       -6z(1+z)\partial_z
\]
in the first chart, and
\[
\pi^*X_b=sY_2,\qquad
Y_2=-\bigl[s(3w+2)+B\bigr]\partial_s
       +6w(1+w)\partial_w
\]
in the second. Since \(b\in(x,y)\), both \(B\) and
\(E(b)\circ\pi\) are divisible by \(t^2\), respectively
\(s^2\). Thus the right-hand sides
\(R_{b,\alpha}\circ\pi/t\) and
\(R_{b,\alpha}\circ\pi/s\) are holomorphic and vanish along the
principal component. Its reduced singularities are \(z=0,-1\)
and \(w=0\). On the remaining regular parts of the adjacent
components the earlier blow-up charts introduce no nonunit common
factor in the lifted vector field (for instance, in the first chart
$\pi^*X_b=2u(v-b)\partial_u-(3u+bv+2v^2)\partial_v$). The right-hand side remains
holomorphic there. Multiplying a saturated vector field by a unit
multiplies the right-hand side by the same unit, so the assertions
are independent of these choices.
\end{proof}

\begin{lemma}[Holonomy detection]
\label{lemma:holonomy-detection}
Let $X$ define a cusp-type foliation and $R\in\mathcal O_2$.
Assume that the saturated transformed right-hand sides are
holomorphic near the exceptional divisor and vanish at its reduced
singularities. For the cocycle on $\Pi$ defined above,
\[
\delta_X(R)=0\text{ after shrinking }U
\quad\Longleftrightarrow\quad
[P]=0\text{ in }H^1(\Pi,\mathcal O_{\Sigma,0}).
\]
\end{lemma}
\begin{proof}
A global solution, which extends holomorphically across $0$ by Hartogs'
theorem, restricted to $\Sigma$ gives a germ $g$ with
$P_\gamma=g\circ\rho(\gamma)-g$, proving necessity.
Conversely, use such a $g$ as initial data and integrate along
paths in $D_0^*$. On return around $\gamma$ the continued value is
$g(z)+P_\gamma(z)=g(\rho(\gamma)(z))$; thus the data agree.
Using the finite flow-box construction just described, these germs
glue near every compact subset of $D_0^*$.
In particular, a compact core containing a circle around each of
the three missing points supplies a single-valued solution on a
full collar of each punctured separatrix. The collar lemma
\ref{lemma:central-saddle-extension} extends that solution across
each reduced saddle. Extensions agree on their collars by the
identity principle, and give a solution near the complete $D_0$.

Each adjacent component minus its attaching corner is a simply
connected regular leaf. Continue from the corner along it using
flow boxes. Homotopy invariance on this leaf makes continuation
single-valued. A finite covering of the complete divisor then gives
a holomorphic solution in one neighborhood of $\mathscr E$.
Properness of $\pi$ gives a solution on $U\setminus\{0\}$ for
some smaller ball; Hartogs' theorem extends it across the origin.
\end{proof}

\begin{proposition}[Prescribed residue and holonomy]
\label{proposition:projective-holonomy-obstruction}
For $b\in\mathfrak m_2$ and $\alpha\in\mathbb C$, let
$P^\alpha$ be the additive cocycle on $\Pi$ for
$X_b(\phi)=R_{b,\alpha}$. The following conditions are equivalent:
\begin{enumerate}
\item $[P^\alpha]=0$ in $H^1(\Pi,\mathcal O_{\Sigma,0})$;
\item $\delta_{X_b}(R_{b,\alpha})=0$ after restriction to a
sufficiently small ball;
\item $X_b(\phi)=R_{b,\alpha}$ has a solution $\phi\in\mathcal O_2$;
\item $\alpha\,df/f+d\phi$ is a moderate generalized integrating
factor for some $\phi\in\mathcal O_2$.
\end{enumerate}
\end{proposition}
\begin{proof}
Lemma~\ref{lemma:transformed-right-hand-side} verifies the transformed
data hypothesis of Lemma~\ref{lemma:holonomy-detection}, giving
the equivalence of (1) and (2); the structure of the reduction used there
is that of Lemma~\ref{lemma:maximal-ideal-cusp}. The remaining equivalences follow from
Lemma~\ref{lemma:cohomological-obstruction} and
Proposition~\ref{proposition:Liouvillianfirst}.
\end{proof}

\begin{remark}
Let $G=\rho(\Pi)$. The cocycle descends to $G$ precisely when
$P^\alpha_\gamma=0$ for every $\gamma\in\ker\rho$. When it does,
its descended class is a coboundary if and only if the class on
$\Pi$ is: the same transverse germ $g$ gives both coboundaries.
The formulation on $\Pi$ includes the periods of these kernel
loops and needs no descent or solvability assumption.
\end{remark}

\section{The synthesis problem}\label{section:synthesis}

Fix \(\alpha\in\mathbb C\), put \(N=6\alpha-5\), and let
\(\psi\in\mathcal O_2^*\). By
Proposition~\ref{proposition:Liouvillianfirst}, prescribing the affine
form \(\alpha\,df/f-d\psi/\psi\) amounts to solving
\[
(E-N)u=H(\psi),\qquad b=\frac{u}{\psi}.
\tag{S}\label{eq:synthesis}
\]
Division by the unit \(\psi\) preserves the maximal ideal, so
\(b(0)=0\) if and only if \(u(0)=0\). We use the weighted
homogeneous decomposition to solve this equation, including its
resonances.

\begin{lemma}[Weighted homogeneous decomposition]
\label{lemma:weighted-decomposition}
Let
\[
\mathcal S=\{2p+3q;\ p,q\in\mathbb Z_{\geq0}\}
=\{0,2,3,4,\ldots\},
\]
and let \(\mathcal P_m\) be the vector space of polynomials that are
weighted homogeneous of degree \(m\) for the weights
\[
\deg(x)=2,\qquad \deg(y)=3.
\]
Every germ \(\psi\in\mathcal O_2\) has a unique expansion
\[
\psi=\sum_{m\in\mathcal S}\psi_m,
\qquad
\psi_m\in\mathcal P_m,
\]
which converges normally on every sufficiently small closed
polydisc. Explicitly, if
\[
\psi(x,y)=\sum_{p,q\geq0}a_{pq}x^py^q,
\]
then
\[
\psi_m(x,y)
=\sum_{\substack{p,q\geq0\\2p+3q=m}}
a_{pq}x^py^q.
\]
Moreover,
\[
E(\psi_m)=m\psi_m,
\qquad
H(\mathcal P_m)\subset\mathcal P_{m+1}.
\]
The same decomposition is valid, coefficientwise, for formal power
series.
\end{lemma}

\begin{proof}
Group the convergent Taylor series by weights $2i+3j$.
Each group is finite, and regrouping preserves normal convergence
on a smaller polydisc. The semigroup generated by two and three
is $\mathcal S$. Directly, $E(x^iy^j)=(2i+3j)x^iy^j$ and
$H(\mathcal P_m)\subset\mathcal P_{m+1}$.
\end{proof}

\begin{lemma}[The synthesis recursion]
\label{lemma:general-synthesis}
Fix $N\in\mathbb C$ and $\psi\in\mathcal O_2^*$. The equation
$(E-N)u=H(\psi)$ is equivalent to
\begin{equation}
(n-N)u_n=H(\psi_{n-1}),\qquad n\in\mathcal S,
\label{eq:synthesis-recursion}
\end{equation}
where $\psi_j=0$ for $j\notin\mathcal S$.
It has a unique solution when $N\notin\mathcal S$.
When $N\in\mathcal S$, solvability is equivalent to
$H(\psi_{N-1})=0$; the component $u_N\in\mathcal P_N$ is then
arbitrary and the other components are uniquely determined.
Every formal solution so obtained is convergent. At $N=0$,
compatibility is automatic and normalization fixes $u_0=0$.
\end{lemma}
\begin{proof}
The identities $E(u_n)=nu_n$ and
$H(\mathcal P_m)\subset\mathcal P_{m+1}$ give
\eqref{eq:synthesis-recursion}. Its only possible zero divisor is
$n=N$, giving exactly the stated compatibility and freedom.
To prove convergence, choose a smaller closed polydisc on which
the differentiated Taylor series $H(\psi)$ converges absolutely.
The nonzero multipliers $(n-N)^{-1}$ are uniformly bounded
(and are $O(n^{-1})$ as $n\to\infty$). Multiplication by them
preserves absolute convergence. The free component is a polynomial.

$\ker H\cap\mathbb C[x,y]=\mathbb C[f]$.
Write $P=A(x,f)+yB(x,f)$, uniquely, using $y^2=f-x^3$.
Since $H(f)=0$, the equation $H(P)=0$ gives
$A_x=0$ and $2(f-x^3)B_x-3x^2B=0$. If $B\ne0$ has
$x$-degree $d$, the leading term of the latter equation is
$-(2d+3)x^{d+2}$ times its leading coefficient in $\mathbb C[f]$,
a contradiction. Thus $B=0$ and $P\in\mathbb C[f]$.
The compatibility condition is consequently
$\psi_{N-1}=cf^j$ for $N-1=6j$, and zero otherwise.
Finally $b=u/\psi$ solves the integrating-factor equation by
Proposition~\ref{proposition:Liouvillianfirst}; normalized solutions
have $b(0)=0$.
\end{proof}

\begin{lemma}[Maximal-ideal cusp criterion]
\label{lemma:maximal-ideal-cusp}
Every $b\in\mathfrak m_2=(x,y)$ defines a cusp-type foliation
$\omega_b=0$ with unique separatrix $\Gamma$ and no saddle-nodes.
\end{lemma}
\begin{proof}
We have $j^1\omega_b=2y\,dy$ and
$\omega_b\wedge df=6bf\,dx\wedge dy$, so the cusp is invariant.
In the two final charts of
Lemma~\ref{lemma:transformed-right-hand-side}, $B=b\circ\pi$ is
divisible by $t^2$ or $s^2$. On $t=0$ the saturated vector field
has singularities at $z=0,-1$, with eigenvalues $(3,-6)$ and
$(-1,6)$; on $s=0$ the remaining corner is $w=0$, with
eigenvalues $(-2,6)$. These are reduced saddles. The earlier
charts have no additional singularities away from the attaching
corners. The minimal cusp resolution therefore reduces the
foliation. At each saddle the only local separatrices are its two
invariant axes; downstairs the only one not contracted is the
strict transform of $\Gamma$. This also agrees with
\cite[\S3, p.~223]{CerveauLoray1998}.
\end{proof}

\begin{remark}[Homogeneous coefficients]
The choice $\phi=0$ gives $(E-N)b=0$. Thus a nonzero coefficient
with a pure logarithmic factor $\alpha\,df/f$ belongs to
$\mathcal P_N$, $N=6\alpha-5$.
\end{remark}

\subsection{Examples}

\begin{example}
For $b=cx^2y$, $N=7$ and $\alpha=2$, the form
$f^{-2}\omega_b$ equals $-d[(1+cy^2)/f]$. Hence
$G=f/(1+cy^2)$ is a holomorphic first integral. This resonant
example will also follow from
Proposition~\ref{proposition:homogeneous-integrability}.
\end{example}

\begin{proposition}[Holomorphic integrability in the nonresonant case]
\label{proposition:nonresonant-holomorphic}
Suppose \(b\in\mathfrak m_2\) admits a moderate generalized
integrating factor \(\alpha\,df/f+d\phi\). If
\[
N=6\alpha-5\notin\{2,3,4,\ldots\},
\]
then \(\mathcal F(b)\) has a reduced holomorphic first integral
\(G=fv\), with \(v\in\mathcal O_2^*\), and
\(\omega_b=w\,dG\) for a unit \(w\). In particular this applies
to every foliation supplied by Theorem~B(1).
\end{proposition}
\begin{proof}
Put \(\psi=e^{-\phi}\), \(u=\psi b\), and \(M=N-1\).
We have \((E-N)u=H(\psi)\) and
\[
(E-N)H(Q)=H((E-M)Q),
\]
since \([E,H]=H\). If \(\alpha\ne1\), then \(M\notin\mathcal S\)
and the series
\[
Q=\sum_{m\in\mathcal S}\frac{\psi_m}{m-M}
\]
converges and satisfies \((E-M)Q=\psi\).
It is a unit because \(Q(0)=-\psi(0)/M\ne0\).
Now \((E-N)(u-H(Q))=0\). If \(N\notin\mathcal S\), this forces
\(u=H(Q)\); if \(N=0\), the difference is constant and vanishes
at the origin, so the same equality holds. Formula~\({\rm(*)}\)
of Remark~\ref{remark:explicit-liouvillian-primitive} gives
\[
\psi f^{-\alpha}\omega_b=6\,d(f^{1-\alpha}Q).
\]
Choose a holomorphic power of the unit \(Q\) and put
\[
G=fQ^{1/(1-\alpha)}.
\]
Then
\[
\omega_b=6(1-\alpha)e^\phi
Q^{-\alpha/(1-\alpha)}\,dG,
\]
whose coefficient is a unit.

If \(\alpha=1\), then \(N=1\). Set
\[
Q_1=\sum_{m\in\mathcal S,\ m>0}\frac{\psi_m}{m}.
\]
The same commutator calculation yields \(u=H(Q_1)\), and
\[
\psi f^{-1}\omega_b=6\,dQ_1+\psi(0)\frac{df}{f}.
\]
Thus \(G=f\exp(6Q_1/\psi(0))\) is the required holomorphic first
integral. Finally, for any unit \(v\), choose its holomorphic roots.
The biholomorphism
\[
(x,y)\longmapsto(xv^{1/3},yv^{1/2})
\]
pulls \(y^2+x^3\) back to \(fv\). This proves the asserted
analytic equivalence with the Hamiltonian cusp.
\end{proof}

\begin{corollary}[Residues of Liouvillian cusps]
\label{corollary:residue-quantization}
If a Liouvillian cusp has no holomorphic first integral, the residue
of its moderate generalized integrating factor is unique and
\[
6\alpha-5\in\{2,3,4,\ldots\}.
\]
If it has a holomorphic first integral, every \(\alpha\in\mathbb C\)
is the residue of such a factor. In either case a factor can be
chosen with \(6\alpha\in\mathbb Z\).
\end{corollary}
\begin{proof}
If \(\omega_b=w\,dG\), with \(G=fv\) reduced, then
\[
\eta_\alpha=\alpha\frac{df}{f}
 +d(\log w+\alpha\log v)
\]
works for every residue. If two different residues \(\alpha_1\)
and \(\alpha_2\) occur with holomorphic parts \(d\phi_1\) and
\(d\phi_2\), subtraction of the affine equations shows that
\[
f\exp\left(\frac{\phi_1-\phi_2}{\alpha_1-\alpha_2}\right)
\]
is a holomorphic first integral. In the remaining case the residue
is unique, and Proposition~\ref{proposition:nonresonant-holomorphic}
places it in the displayed resonant set. This also gives
\(6\alpha\in\mathbb Z\); in the holomorphic case choose \(\alpha=0\).
\end{proof}

\begin{example}[A resonant Liouvillian cusp without holomorphic first integral]
\label{example:resonant-nonholomorphic}
Take \(b=cx\), where \(c\ne0\). Then \(E(b)=2b\), so
\(R_{b,7/6}=0\). Hence \(\eta=(7/6)\,df/f\) is a moderate
generalized integrating factor, and \(f^{-7/6}\omega_b\) is closed.
For \(t=x^3/y^2\), a Liouvillian primitive on a domain with fixed
branches is
\[
-6f^{-1/6}+c\int^t s^{-1/3}(1+s)^{-7/6}\,ds.
\]
There is no holomorphic first integral. Indeed,
Corollary~\ref{corollary:holomorphic-integrability} would require
\[
(H-cxE)(\phi)=-7cx.
\]
The left side has no weighted homogeneous component of degree two:
\(H\) raises weight by one, \(\mathcal P_1=0\), and \(E\) kills
constants. The right side has a nonzero component of that weight.
This example belongs to the resonant part of the synthesis
recursion (Lemma~\ref{lemma:general-synthesis}), in contrast with the nonresonant conclusion of Theorem~B(1).
\end{example}

\begin{proposition}[Holomorphic integrability in a homogeneous resonance]
\label{proposition:homogeneous-integrability}
Let $N\geq2$ and $b\in\mathcal P_N$. Then $\alpha=(N+5)/6$
gives the moderate factor $\alpha\,df/f$, and
\[
\mathcal F(b)\text{ has a nonconstant holomorphic first integral}
\quad\Longleftrightarrow\quad b\in H(\mathcal P_{N-1}).
\]
\end{proposition}
\begin{proof}
The factor identity follows from $E(b)=Nb$.
If $b=H(q)$ with $q\in\mathcal P_{N-1}$, put
$Q=q-1/(N-1)$. Then $Q$ is a unit,
$(E-(N-1))Q=1$, and formula (*) gives
\[
f^{-\alpha}\omega_b=6\,d(f^{1-\alpha}Q).
\]
Consequently $G=fQ^{-6/(N-1)}$ is a holomorphic first integral,
using a holomorphic power of the unit.
Conversely, Corollary~\ref{corollary:holomorphic-integrability}
gives $(H-bE)(\phi)=-(N+5)b$. Since $E$ kills constants,
$bE(\phi)$ has weighted order at least $N+2$. The component of
weight $N$ therefore reads $H(\phi_{N-1})=-(N+5)b$, proving
membership in the image.
\end{proof}

\begin{lemma}[The homogeneous obstruction]
\label{lemma:homogeneous-cokernel}
For $N\geq1$,
\[
\dim\bigl(\mathcal P_N/H(\mathcal P_{N-1})\bigr)
=\begin{cases}1,&N\equiv0,2\pmod6,\\0,&\text{otherwise}.\end{cases}
\]
\end{lemma}
\begin{proof}
Counting monomials $x^iy^j$ with $2i+3j=m$ gives
$\dim\mathcal P_m=\lfloor m/6\rfloor+1$, except when
$m\equiv1\pmod6$, when the dimension is $\lfloor m/6\rfloor$.
The kernel of $H$ on $\mathcal P_{N-1}$ is one-dimensional if
$6\mid N-1$, and zero otherwise. Rank-nullity gives the formula.
\end{proof}

\begin{proposition}[Sharp residues]
\label{proposition:sharp-residues}
If $\mathcal F(b)$ has a Liouvillian but no holomorphic first
integral, its unique moderate generalized integrating factor has
residue $\alpha=1+k/6$, where $k\geq1$ and $\gcd(k,6)=1$.
Every such residue occurs with $b\in\mathcal P_{k+1}$.
\end{proposition}
\begin{proof}
Its projective holonomy $G$ is solvable and infinite, hence
nonabelian. By Corollary~\ref{corollary:analytic-Hk-model}, choose
a holomorphic transverse coordinate $z$ with $G\subset H_k$.
On $w=z^{-k}$ each element acts affinely:
\[
w\circ h_{\lambda,\mu}=\lambda^{-k}w+\lambda^{-k}\mu.
\]
The kernel of this affine action consists of rotations with
$\lambda^k=1$ and $\mu=0$; its intersection with the germs tangent
to the identity is trivial. If $2\mid k$, the affine image of
$h_2$ is a translation of finite order, hence the identity. The
image of $G$ would then be cyclic. Every commutator would lie in
the kernel and be tangent to the identity, forcing $G$ to be
abelian. The same argument with $h_3$ excludes $3\mid k$.

The affine form constructed from the transverse symmetry
$z^{k+1}\partial_z$ in Lemma~\ref{Lemma:nonsingularpart} has
residue $k+1$ along $D_0$ for a saturated generator: in a regular
flow box $\widetilde\omega=a(z,t)\,dz$, its expression is
$d\log(a(z,t)z^{k+1})$. The actual pullback $\pi^*\omega_b$
has multiplicity five along $D_0$. For example, in the chart
$(x,y)=(t^2z,t^3z^2)$,
\[
\pi^*\omega_b=t^5z^2
\bigl[6z(1+z)\,dt+(t(3+4z)-B)\,dz\bigr],\quad B=b\circ\pi.
\]
Thus the corrected affine form $\widehat\eta$ of
Lemma~\ref{lemma:lift} has residue $k+6$ along $D_0$.
The extension and descent proved there preserve that residue.
Downstairs $\eta=\alpha\,df/f+d\phi$, and $\pi^*f$ has
multiplicity six along $D_0$. Therefore $6\alpha=k+6$.

Here the index $k$ of $H_k$ is determined by $G$: the group
$G^{(1)}=\{g\in G: g'(0)=1\}$ is not trivial, because $G$ is
nonabelian and solvable, and every nonidentity element of
$G^{(1)}\subset H_k$ has the form $z-(\mu/k)z^{k+1}+\cdots$ with
$\mu\neq0$, so $z^{k+1}$ is its leading term after $z$. Moreover, the form $\eta$ obtained from
$\xi=z^{k+1}\partial_z$ is a moderate generalized integrating factor
of $\omega_b$ (Proposition~\ref{proposition:generalizedfactorconstruction});
by the uniqueness shown next, it is \emph{the} moderate factor of
the statement, so its residue is the residue $\alpha$ of the statement.

Uniqueness of the residue follows from
Corollary~\ref{corollary:residue-quantization}. If two moderate
factors had that same residue, their difference would be
$d\chi$, with $X_b(\chi)=0$. A nonconstant $\chi$ would be a
holomorphic first integral; thus the two factors coincide.
Finally, for each $k\geq1$ coprime to six, $N=k+1$ is congruent
to $0$ or $2$ modulo six. Lemma~\ref{lemma:homogeneous-cokernel}
provides $b\in\mathcal P_N\setminus H(\mathcal P_{N-1})$.
Proposition~\ref{proposition:homogeneous-integrability} gives a
Liouvillian cusp without a holomorphic first integral and with
residue $(N+5)/6=1+k/6$.
\end{proof}

\begin{proposition}[Explicit first integrals]
\label{proposition:explicit-hypergeometric}
Let $k\geq1$, $N=k+1$, $\alpha=(N+5)/6=1+k/6$, and
$b=\sum_{2i+3j=N}a_{ij}x^iy^j\in\mathcal P_N$. On a simply connected domain
where a cube root $\eta$ of $y$ is fixed, put $t=x^3/y^2$,
$t^{1/3}:=x\eta^{-2}$, $f^{-\alpha}:=\eta^{-(N+5)}(1+t)^{-\alpha}$
(we assume the domain avoids $\{y=0\}\cup\{f=0\}$ and meets
$\{|t|<1\}$ in a connected set, on which $(1+t)^{-\alpha}$ is the principal
branch; it is continued analytically along paths in the domain) and $f^{-k/6}:=f\cdot f^{-\alpha}$. In the integrals,
$s^{(i-2)/3}:=(s^{1/3})^{\,i-2}$ and $(1+s)^{-\alpha}$ are given on that connected set by the segment $[0,t]$, with $s^{1/3}=t^{1/3}$ and the principal
branch of $(1+s)^{-\alpha}$ at $s=t$, and the integral
is continued analytically along paths in the domain; then
$d\bigl(\int_0^t\cdots\bigr)=t^{(i-2)/3}(1+t)^{-\alpha}dt$ holds on the whole
domain. Also
$t^{p_i}:=(t^{1/3})^{i+1}$. The function
\[
\Phi_b=-\frac6k\,f^{-k/6}+\sum_{2i+3j=N}a_{ij}\int_0^t
s^{(i-2)/3}(1+s)^{-\alpha}\,ds
\]
satisfies $d\Phi_b=f^{-\alpha}\omega_b$. For $|t|<1$,
\[
\int_0^t s^{(i-2)/3}(1+s)^{-\alpha}\,ds
=\frac{t^{p_i}}{p_i}\,{}_2F_1(\alpha,p_i;p_i+1;-t),\qquad p_i=\frac{i+1}3,
\]
and elsewhere by analytic continuation. Hence $\Phi_b$ is a Liouvillian
first integral of $\mathcal F(b)$. If $\gcd(k,6)=1$ and
$b\notin H(\mathcal P_k)$, then $\mathcal F(b)$ has no holomorphic first
integral, its moderate factor has residue $1+k/6$, and its holonomy group is
conjugate to $G_k$.
\end{proposition}
\begin{proof}
First, $f^{-\alpha}df=d\bigl(f\,f^{-\alpha}/(1-\alpha)\bigr)$ and
$1-\alpha=-k/6$, which gives the first term. Next, $f=\eta^6(1+t)$ and
$dt=(x^2/y^3)\,\theta$. For a monomial with $2i+3j=N$, using
$x=t^{1/3}\eta^2$ and $y=\eta^3$ (only integer powers of $\eta$ occur),
\[
f^{-\alpha}x^iy^j\theta
=(1+t)^{-\alpha}\,\eta^{-(N+5)}\,x^{i-2}y^{\,j+3}\,dt
=(1+t)^{-\alpha}\,t^{(i-2)/3}\,\eta^{\,e}\,dt,
\]
where $e=-(N+5)+2(i-2)+3(j+3)=2i+3j-N=0$; that is,
$f^{-\alpha}x^iy^j\theta=t^{(i-2)/3}(1+t)^{-\alpha}\,dt$. Summing gives
$f^{-\alpha}\omega_b=d\bigl(-\tfrac6kf^{-k/6}\bigr)
+\sum a_{ij}t^{(i-2)/3}(1+t)^{-\alpha}dt$. The exponents satisfy
$(i-2)/3>-1$, so the integrals from $0$ converge. The hypergeometric form
is the standard expansion of
$\int_0^ts^{p-1}(1+s)^{-\alpha}ds$ with $p=p_i$. The last assertions
follow from Proposition~\ref{proposition:homogeneous-integrability},
Lemma~\ref{lemma:homogeneous-cokernel}, and Theorem~D, whose proof below
uses only Proposition~\ref{proposition:sharp-residues}.
\end{proof}

\begin{proof}[Proof of Theorem B]
Set $\psi=e^{-\phi}$ and $u=\psi b$.
Lemma~\ref{lemma:general-synthesis} gives the coefficientwise
solutions of $(E-N)u=H(\psi)$ and their convergence. For
$N\notin\{2,3,\ldots\}$ there is a unique normalized solution
$u(0)=0$: at $N=0$ this fixes the free constant, and otherwise
the degree-zero equation forces it to vanish. The holomorphic
conclusion follows from
Proposition~\ref{proposition:nonresonant-holomorphic}.
For $N\geq2$, compatibility is $H(\psi_{N-1})=0$ and the free
component is $u_N\in\mathcal P_N$, giving the affine family in
(2). Lemma~\ref{lemma:maximal-ideal-cusp} verifies the cusp
hypotheses. Proposition~\ref{proposition:sharp-residues} proves (3).
\end{proof}

\section{The projective holonomy groups of cusp foliations}
\label{section:holonomy-classification}

\begin{proof}[Proof of Theorem D]
\emph{Case~(1).} Suppose $G$ is finite. By
Lemma~\ref{lemma:finite-holonomy}, $G$ is cyclic of order six, generated
in a linearizing coordinate by $z\mapsto e^{2\pi i/6}z$, and
$\mathcal F(b)$ has a holomorphic first integral. Conversely, let
$\mathcal F(b)$ have a holomorphic first integral $\Psi$ and let $\Sigma$
be a transversal to $D^*$. Since $\Sigma$ is transverse to the leaves,
$\Psi\circ\pi|_\Sigma$ is not constant; subtracting its value at
$\Sigma\cap D^*$, write it as $c\,w^m$ in a coordinate $w$ centered at
that point, with $m\geq1$. Every $g\in G$ preserves it, so
$w\circ g=\zeta_gw$ with $\zeta_g^m=1$. The map $g\mapsto\zeta_g$ is
injective, so $G$ embeds in $\mathbb Z/m$, and is finite.

\emph{Case~(2).} Suppose $G$ is solvable and infinite. Since $h_2,h_3$ are
periodic, an abelian $G$ would be finite, so $G$ is nonabelian.
Corollary~\ref{corollary:analytic-Hk-model} gives a holomorphic
coordinate in which $G\subset H_k$. Since $G\subset H_k$, the group $G^{(1)}$ of
its elements tangent to the identity lies in $\{h_{1,\mu}\}$, hence is
abelian; it is nontrivial, because otherwise $G$ would embed in
$\mathbb C^*$ through its derivative. Every nonidentity element of
$G^{(1)}\subset H_k$ is $h_{1,\mu}$ with $\mu\neq0$, and
\[
h_{1,\mu}(z)=z(1+\mu z^k)^{-1/k}=z-\frac\mu kz^{k+1}+O(z^{2k+1}).
\]
So $k$ is the order of contact minus one, and is therefore invariant under
analytic conjugacy; this proves the uniqueness of $k$. As in the proof of
Proposition~\ref{proposition:sharp-residues}, $\gcd(k,6)=1$.

In the coordinate $w=z^{-k}$, $h_{\lambda,\mu}$ acts by
$w\mapsto\lambda^{-k}(w+\mu)$. The derivative homomorphism takes values in
$\mu_6$, and $\lambda\mapsto\lambda^{-k}$ is a bijection of $\mu_6$ since
$\gcd(k,6)=1$. An element in the kernel of the affine action has
$\lambda^k=1$ and $\mu=0$, hence $\lambda=1$ and the element is trivial.
So the affine action is faithful. Now $h_2$ acts by $w\mapsto-(w+\mu_2)$,
and $h_3$ by $w\mapsto\eta(w+\mu_3)$ with $\eta=\varepsilon^{-k}\ne1$, a
primitive cube root of unity. Conjugation by the translation
$w\mapsto w+s$, that is, by $z\mapsto z(1+sz^k)^{-1/k}\in H_k$, moves the
fixed point of $h_3$ to $0$, so that $h_3$ becomes $w\mapsto\eta w$, i.e.
$z\mapsto\varepsilon z$. Then $h_2$ becomes $w\mapsto-w+c$. If $c=0$ the
group is $\mu_6$, finite; hence $c\ne0$, and the linear map $w\mapsto w/c$,
that is, a linear change of $z$, gives $c=1$. Thus $G$ is conjugate to
$\langle\iota,\sigma_k\rangle=G_k$, with $h_3\mapsto\iota$, $h_2\mapsto\sigma_k$.

In the $w$-coordinate $G_k=\langle A,B\rangle$ with $A(w)=\eta w$ and
$B(w)=1-w$ acts by Euclidean motions. Its elements are $w\mapsto\varrho w+c$ with
$\varrho\in\mu_6$ and $c\in\mathbb Z[\varepsilon]$, so the group is
discrete, and $G_k/G_k^{(1)}\cong\mu_6$. A direct computation gives
\[
ABA^{-1}B^{-1}(w)=w+\eta-1,
\]
and conjugating by $A$ gives the translation by $\eta(\eta-1)$. These two
translations are linearly independent over $\mathbb R$. Moreover, all
translations in $G_k$ lie in $(1-\eta)\mathbb Z[\varepsilon]$: every element maps
$0$ into $\mathbb Z[\varepsilon]$, and modulo the ideal $(1-\eta)$ (of index
three) $A$ acts trivially and $B$ as $w\mapsto1-w$, while a word with
trivial rotation part contains an even number of $B$'s, so its translation
part is $\equiv0$. Hence the translation subgroup, which is $G_k^{(1)}$ since $\lambda=1$ if and only if $\varrho=1$,
is a lattice of rank two. A discrete group of orientation-preserving
isometries of the plane with a rank-two translation lattice and point group
$\mu_6$ is the plane group $p6\cong\mathbb Z[\varepsilon]\rtimes\mathbb Z/6$.

The group $G$ is solvable, so by
Proposition~\ref{proposition:liouvillian-moderate} the foliation has a
Liouvillian first integral. It has no holomorphic one, since $G$ is
infinite and Case~(1) holds. Proposition~\ref{proposition:sharp-residues}
gives $6\alpha=k+6$ for the residue $\alpha$, with the same $k$: that
proof uses the index $k$ of the $H_k$-model of $G$. Hence
$6\alpha-5=k+1$.

For the converse, let $k\geq1$ with $\gcd(k,6)=1$ and
$b\in\mathcal P_{k+1}\setminus H(\mathcal P_k)$; such $b$ exists by
Lemma~\ref{lemma:homogeneous-cokernel}. By
Proposition~\ref{proposition:homogeneous-integrability}, $\alpha\,df/f$
with $\alpha=(k+6)/6$ is a moderate generalized integrating factor and
there is no holomorphic first integral. The foliation is Liouvillian, so
$G$ is solvable by Proposition~\ref{proposition:liouvillian-moderate},
and infinite by Case~(1). Let $G$ be conjugate to $G_{k'}$. The residue
of the moderate factor is unique by
Corollary~\ref{corollary:residue-quantization}, so
$6\alpha-5=k'+1$ and $k'=k$.

\emph{Case~(3).} If $G$ is not solvable,
Proposition~\ref{proposition:liouvillian-moderate} shows that there is no
Liouvillian first integral. This case occurs by
\cite[\S3, p.~223 and Theorem~2]{CerveauLoray1998}, as recalled in
Section~2.

The three cases are mutually exclusive, and the groups in cases (1) and
(2) are exactly $\mathbb Z/6$ and the $G_k$, $\gcd(k,6)=1$. The finite
case does not occur in case~(2), and each $G_k$ occurs by the converse
above.
\end{proof}

\subsection{Examples for Theorems A, B and D}
\label{subsec:examples}
Now we give examples illustrating the results in Theorems A, B and D. 
Write $f=y^2+x^3$, $\theta=3y\,dx-2x\,dy$, $\varepsilon=e^{2\pi i/3}$,
$E=2x\partial_x+3y\partial_y$, $H=2y\partial_x-3x^2\partial_y$.

\begin{example}[Theorems A, B and D, $k=1$]
\label{example:k1}
Let $b=cx$, $c\neq0$. Then $N=2$, $\alpha=7/6$, and
$R_{b,7/6}=2b-E(b)=0$, so condition~(2) of Theorem~A holds with $\phi=0$
and $f^{-7/6}\omega_b$ is closed. Its primitive is
\[
-6f^{-1/6}+\frac{3c}{2}\,t^{2/3}\,
{}_2F_1\!\left(\tfrac76,\tfrac23;\tfrac53;-t\right),\qquad t=\frac{x^3}{y^2}.
\]
Since $b\in\mathcal P_2$ and $H(\mathcal P_1)=0$, we have
$b\notin H(\mathcal P_1)$; there is no holomorphic first integral, the
residue is $1+1/6$, and Theorem~D gives $k=1$: the projective holonomy
group is conjugate to $G_1=\langle\varepsilon z,\,-z/(1-z)\rangle$, a
group of M\"obius transformations acting on $w=1/z$ by
$w\mapsto\varepsilon^{-1}w$ and $w\mapsto1-w$.
\end{example}

\begin{example}[Theorems B and D, $k=5$; a hyperplane decides]
\label{example:k5}
In weighted degree six, $\mathcal P_6=\langle x^3,y^2\rangle$ and
$H(\mathcal P_5)=\mathbb C\,(2y^2-3x^3)$, because $H(xy)=2y^2-3x^3$.
\begin{enumerate}
\item[(a)] $b=2y^2-3x^3=H(xy)$. Then $G=f\,(xy-\tfrac15)^{-6/5}$ is a
holomorphic first integral, and the holonomy group is cyclic of order six.
\item[(b)] $b=f=y^2+x^3\notin H(\mathcal P_5)$. Then $\alpha=11/6$, the
foliation has no holomorphic first integral, and
$f^{-11/6}\omega_b$ has the primitive
\[
\Phi=-\tfrac65f^{-5/6}+B_{x^3/f}\!\left(\tfrac13,\tfrac12\right),
\]
where $B_u(a,b)=\int_0^us^{a-1}(1-s)^{b-1}ds$ is the incomplete Beta
function (this is Proposition~\ref{proposition:explicit-hypergeometric}
with $\int_0^t s^{-2/3}(1+s)^{-5/6}ds$, after $u=t/(1+t)$). By
Theorem~D the holonomy group is conjugate to the infinite group $G_5$,
whose nonidentity elements tangent to the identity have contact order $6$.
\end{enumerate}
The two foliations have the same weighted degree and differ by one
hyperplane condition, yet their holonomy groups are $\mathbb Z/6$ and
$G_5$.
\end{example}

\begin{example}[Theorem D, three cases]
Examples~\ref{example:k1} and \ref{example:k5} give the
groups $G_1$, $G_5$ and $\mathbb Z/6$. A cusp foliation with
nonsolvable holonomy, for instance one whose holonomy group is the free
product $\mathbb Z/2*\mathbb Z/3$
\cite[\S3, p.~223 and Theorem~2]{CerveauLoray1998}, has no Liouvillian
first integral by Theorem~A.
\end{example}

\section{Mattei-Moussu type theorems for cusps}

We now derive variants of the classical Mattei--Moussu theorem
\cite{MatteiMoussu80} for cusp singularities.

\begin{lemma}[Closed countable invariant transverse sets]
\label{lemma:nakai-closed-set}
A finitely generated nonsolvable group of germs in
\(\operatorname{Diff}(\mathbb C,0)\) admits no nonempty countable invariant
subset which is closed in a punctured representative and has the
origin in its closure.
\end{lemma}
\begin{proof}
We start recalling a basic consequence of \cite{Nakai1994}. 
Here an orbit is an orbit of the pseudogroup generated by a fixed
representative of a finite generating set on a fixed disc.
Since the group is  nonsolvable, Nakai's separatrix theorem
\cite[Theorem~1 and properties~(2)--(4), p.~570]{Nakai1994}
gives a basin containing a neighborhood of the origin and an
invariant real separatrix set $S$, possibly reduced to the origin.
In suitable holomorphic coordinates, its germ consists of the origin
and some branches of $\operatorname{Im}(z^k)=0$. Every orbit meeting
a connected component of the complement of $S$ is dense in that
component. Likewise, every orbit meeting a connected component of
$S\setminus\{0\}$ is dense in that component. Thus no sufficiently
small nonzero orbit is discrete in the punctured neighborhood,
including orbits on the real separatrix. A closed invariant set
containing such an orbit must contain the corresponding region or arc,
and cannot be countable. Applying this to a nonzero point of the
proposed set sufficiently close to the origin gives a contradiction.
\end{proof}

\begin{proposition}[A closed leaf accumulating at the cusp]
\label{proposition:closed-leaf-solvable}
Let \(\mathcal F(b)\) be a cusp-type foliation with separatrix
\(\Gamma\). If a nonseparatrix leaf \(L\) in a sufficiently small
representative \(V\) is closed in \(V\setminus\Gamma\) and
\(0\in\overline L^{\,V}\), its projective holonomy is solvable.
\end{proposition}
\begin{proof}
Choose a small projective transversal \(\Sigma\) and fixed
representatives of the generating holonomy paths whose lifts stay
in \(\pi^{-1}(V)\). Set
\[
A=\widetilde L\cap\Sigma^*,\qquad
\Sigma^*=\Sigma\setminus\{0\}.
\]
This set is closed in \(\Sigma^*\), because \(L\) is closed off
\(\Gamma\), and is invariant under the chosen holonomy
pseudogroup. It is countable: a leaf is a second-countable immersed
Riemann surface and its transverse intersection has discrete
preimage in that surface. 

For every smaller transverse disc, the nested saturation lemma
\ref{lemma:complete-cusp-transversal} gives a neighborhood of the
origin, off \(\Gamma\), whose points can be connected to that
disc by leafwise paths in \(V\). Since \(L\) accumulates at the
origin, it meets this neighborhood. The connecting paths remain
in the same \(V\)-leaf \(L\), so \(A\) meets every smaller
punctured disc. Thus \(0\in\overline A\).
If the projective holonomy were nonsolvable,
Lemma~\ref{lemma:nakai-closed-set} would contradict these properties
of \(A\). Hence it is solvable.
\end{proof}

\begin{corollary}
\label{corollary:one-closed-leaf}
Under the hypotheses of
Proposition~\ref{proposition:closed-leaf-solvable},
\(\omega_b\) admits a moderate generalized integrating factor and
\(\mathcal F(b)\) admits a nonconstant Liouvillian first integral.
\end{corollary}
\begin{proof}
Apply Proposition~\ref{proposition:liouvillian-moderate} to the
solvable projective holonomy.
\end{proof}

\begin{lemma}[Closed leaves and parabolic holonomy]
\label{lemma:closed-leaf-finite-orbit}
Fix a representative \(V\) and projective holonomy paths whose
lifts stay in \(\pi^{-1}(V)\). If the projective holonomy contains
a nonidentity germ \(h\) tangent to the identity, there is a
punctured transverse disc such that no leaf of \(\mathcal F|_V\)
closed in \(V\) meets its blow-down image.
\end{lemma}
\begin{proof}
For a nonidentity parabolic germ, every sufficiently small nonzero
point is in the forward basin of \(h\) or of \(h^{-1}\), with the
corresponding iterates remaining in a fixed small representative
and converging to zero. This is the attracting-repelling flower
property; see \cite[Proposition~2.4]{Nakai1994}.
Represent \(h\)
by a fixed word of the projective generators and choose the disc
so that all the lifted paths for that word and its inverse are
defined inside \(\pi^{-1}(V)\) whenever needed. The iterates of a
point in this disc therefore lie on the same \(V\)-leaf, and their
blow-downs converge to the origin. Such a nonseparatrix leaf cannot
be closed in \(V\).
\end{proof}

\begin{proposition}[Closed leaves accumulating at the origin]
\label{proposition:manyclosedleaves}
Suppose that a representative \(V\) contains nonseparatrix leaves
\(L_j\), each closed in \(V\), and points \(p_j\in L_j\) tending
to the origin. Then the projective holonomy is finite, and the
foliation admits a nonconstant holomorphic first integral.
\end{proposition}
\begin{proof}
The derivative homomorphism of the projective group \(G\) has
finite image, generated by \(-1\) and \(e^{2\pi i/3}\). If \(G\)
were infinite, its kernel would contain a nonidentity germ tangent
to the identity. Choose the small transverse disc furnished by
Lemma~\ref{lemma:closed-leaf-finite-orbit}. By the nested saturation
lemma, all points sufficiently close to the origin, off
\(\Gamma\), can be connected to this disc by paths inside \(V\).
For large \(j\), the point \(p_j\) can be so connected; the path
lies in \(L_j\), contradicting its closedness in \(V\). Hence
\(G\) is finite. Lemma~\ref{lemma:finite-holonomy} gives a holomorphic first
integral.
\end{proof}

\begin{proof}[Proof of Theorem C]
The preparation theorem puts the foliation in the form
\(\mathcal F(b)\), with \(b\in\mathfrak m_2\).
For assertion~{\rm(1)}, apply
Proposition~\ref{proposition:closed-leaf-solvable} and
Corollary~\ref{corollary:one-closed-leaf}.
For assertion~{\rm(2)}, apply
Proposition~\ref{proposition:manyclosedleaves} in the fixed
representative appearing in its hypothesis.
\end{proof}

\begin{remark}
The accumulation requirement in assertion~{\rm(1)} excludes leaves
which are closed but remain away from the singularity.
In assertion~{\rm(2)}, all closed leaves belong to one fixed
representative and have points tending to the singularity.
\end{remark}

Next we have an illustration of Theorem C: 
\begin{example}
\label{example:theorem C}
If $\mathcal F(b)$ has a holomorphic first integral $\Psi$ with
$\Psi(0)=0$, its connected level sets $\{\Psi=c_j\}$, $c_j\to0$ (each is connected and
saturated, hence a single leaf, and avoids $\Gamma$ since $\Psi|_\Gamma=0$), are
leaves closed in $U$ with points tending to the origin, so the
hypothesis of Theorem~C(2) holds; Theorem~C(2) says that in this class
it is equivalent to the existence of a holomorphic first integral.
For $b=cx$ of Example~\ref{example:k1} there is none, and indeed
the group $G_1$ has nonidentity elements tangent to the identity, so
Lemma~\ref{lemma:closed-leaf-finite-orbit} shows that no leaf closed in
$V$ meets a small punctured transverse disc. For $b=0$ the leaves
$\{f=c\}$ are closed, and Theorem~C(2) applies.
\end{example}

\begin{lemma}[Attracting cycle for nonsolvable projective holonomy]
\label{lemma:nonsolvable-attracting-cycle}
Let \(\mathcal F\) be a cusp-type foliation and let \(G\) be its
projective holonomy group. If \(G\) is nonsolvable, then, on every
sufficiently small projective transversal, there exist discs
\[
\Delta_1\Subset \Delta\Subset\Sigma^*
\]
and an element \(h\) of a representative of the projective holonomy
pseudogroup such that
\[
h(\Delta)\subset \Delta_1.
\]
Consequently, \(h\) has a fixed point \(p\in \Delta_1\) satisfying
\[
|h'(p)|<1.
\]
The point \(p\) determines a closed path in a nonseparatrix leaf
whose holonomy is attracting.
\end{lemma}

\begin{proof}
The attracting-fixed-point construction for nonsolvable groups of
germs, obtained from Nakai's local dynamics, gives a representative
of the projective holonomy pseudogroup and discs
\[
\Delta_1\Subset \Delta
\]
for which \(h(\Delta)\subset \Delta_1\), replacing \(h\) by \(h^{-1}\)
if necessary to obtain the attracting direction; see
\cite[Th\'eor\`eme, p.~444]{BelliartLiousseLoray1997} and
\cite[Theorem~1, p.~55]{Wirtz1998}. Here, since \(G\) is nonsolvable,
\(G^{(1)}=\{g\in G:\ g'(0)=1\}\) is nonabelian (otherwise \(G\) would be solvable by
Proposition~\ref{prop:solvable-equivalences}), hence nonsolvable, so Wirtz's theorem for pairs applies. To produce the pair, choose noncommuting \(f,g\in G^{(1)}\); if their orders of tangency to the identity differ, use \((f,g)\), and otherwise replace \(g\) by the nonidentity commutator \([f,g]\), whose order of tangency is strictly higher than that of \(f\) \cite[\S1.1, p.~20]{Paul}. (If \([f,g]\) commuted with both \(f\) and \(g\), then \(\langle f,g\rangle\) would be nilpotent, hence solvable; so one of the pairs \((f,[f,g])\), \((g,[f,g])\) is noncommuting, and in either pair the orders of tangency differ.) In particular,
Wirtz's construction gives fixed points with
arbitrarily small derivative modulus; see \cite[Theorem~1 and its proof, pp.~55--61, especially p.~61]{Wirtz1998}.
The
Earle--Hamilton fixed-point theorem
\cite{EarleHamilton1970}, or equivalently the Schwarz--Pick lemma
in a conformal coordinate on \(\Delta\), gives a unique fixed point
\(p\in \Delta_1\). Moreover,
\[
|h'(p)|<1.
\]

Let \(\delta\) be a loop in the regular part of the principal
exceptional component inducing \(h\). The lift \(\delta_p\) that
begins at \(p\) ends at \(h(p)=p\), and is therefore a closed path
in the leaf of the transformed foliation through \(p\). Since
\(p\) does not belong to the exceptional divisor, blowing down
\(\delta_p\) gives a closed path \(\gamma_p\) in a
nonseparatrix leaf of \(\mathcal F\). The blow-down map is
biholomorphic near this path, so its holonomy germ is analytically
conjugate to the germ of \(h\) at \(p\). In particular, it is
attracting.
\end{proof}

\begin{lemma}[Holonomy of nonseparatrix leafwise loops]
\label{lemma:periodic-leafwise-holonomy}
If a cusp-type foliation admits a Liouvillian first integral, there
is a neighborhood \(U\) such that the holonomy \(h_\gamma\) of
every closed path in a leaf of \(\mathcal F|_{U\setminus\Gamma}\)
satisfies \(h_\gamma^6=\operatorname{Id}\). In particular such a
holonomy germ cannot be attracting.
\end{lemma}
\begin{proof}
By Corollary~\ref{corollary:residue-quantization}, choose a moderate
generalized integrating factor \(\alpha\,df/f+d\phi\) with
\(6\alpha\in\mathbb Z\). The multivalued form
\[
\Omega=e^{-\phi}f^{-\alpha}\omega_b
\]
is closed and nowhere zero on a sufficiently small
\(U\setminus\Gamma\). Its continuation along a loop \(\gamma\)
multiplies it by \(c=e^{-2\pi i\alpha n}\), where \(n\in\mathbb Z\)
is the winding number of \(f\) along \(\gamma\). Thus \(c^6=1\).
A local primitive \(t\) is a transverse coordinate. Its continuation
along \(\gamma\) is \(ct+d\), for a constant \(d\), and constancy
along the nearby lifted leafwise paths gives
\[
c\,t\circ h_\gamma+d=t.
\]
Hence \(h_\gamma\) is affine in the coordinate \(t\). It fixes the
base point, so after centering \(t\) there it is multiplication by
\(c^{-1}\). Its sixth iterate is the identity.
\end{proof}

\begin{theorem}[Topological invariance of Liouvillian integrability]
\label{theorem:topological-invariance-liouvillian}
Let \(\mathcal F_1\) and \(\mathcal F_2\) be cusp-type foliation
germs at \(0\in\mathbb C^2\). Suppose that they are topologically
equivalent: there exists a germ of homeomorphism
\(
\Phi:(\mathbb C^2,0)\longrightarrow(\mathbb C^2,0)
\)
admitting a representative
\(
\Phi:V\longrightarrow\Phi(V),
\)
where \(V\) is a neighborhood of the origin, which maps the leaves
of \(\mathcal F_1|_V\) onto the leaves of
\(\mathcal F_2|_{\Phi(V)}\). Then
\[
\mathcal F_1\text{ admits a Liouvillian first integral}
\quad\Longleftrightarrow\quad
\mathcal F_2\text{ admits a Liouvillian first integral}.
\]
\end{theorem}

\begin{proof}
The proof avoids lifting the equivalence to
the reduction: it detects nonsolvable projective holonomy through an
attracting holonomy loop in a nonseparatrix leaf. 
By symmetry it suffices to show that nonintegrability of
\(\mathcal F_1\) implies nonintegrability of \(\mathcal F_2\).
Suppose that \(\mathcal F_1\) has no Liouvillian first integral.
By Proposition~\ref{proposition:liouvillian-moderate}, its
projective holonomy \(G_1\) is nonsolvable. Suppose, for a
contradiction, that \(\mathcal F_2\) is Liouvillian integrable.
Choose the neighborhood \(U_2\) of
Lemma~\ref{lemma:periodic-leafwise-holonomy} and shrink the
representative of the equivalence so that \(\Phi(V)\subset U_2\).

The equivalence sends nonseparatrix leaves of \(\mathcal F_1\) to
nonseparatrix leaves of \(\mathcal F_2\). Indeed, suppose a nonseparatrix
leaf \(L_1\) had \(\Phi(L_1)\subset\Gamma_2\). Then \(\Phi(L_1)=\Gamma_2\setminus\{0\}\)
(a leaf contained in the curve is open in it), which is closed off the origin
and accumulates at it. So \(L_1\) is closed in \(V\setminus\Gamma_1\) and
accumulates at \(0\), and Proposition~\ref{proposition:closed-leaf-solvable}
would make \(G_1\) solvable, a contradiction.

By Lemma~\ref{lemma:nonsolvable-attracting-cycle}, chosen inside
\(V\), there is a closed path \(\gamma_1\) in a nonseparatrix
leaf of \(\mathcal F_1\) whose holonomy \(h_1\) is attracting.
Its image \(\gamma_2=\Phi\circ\gamma_1\) is a closed path in a
nonseparatrix leaf of \(\mathcal F_2\) inside \(U_2\).
The holonomy germs \(h_1\) and \(h_2\) are topologically
conjugate. To recall the local justification, cover the path by a
finite chain of flow boxes. After refining the chain, the image of
a connected plaque lies in one target plaque: its transverse
coordinate is a continuous map into the countable transverse
intersection of one leaf and hence is constant. Projection along
target plaques converts the image of a small analytic transversal
into an analytic transversal and gives the transverse homeomorphism
conjugating the return germs. Local injectivity and openness of this
projection follow from the same plaque property for \(\Phi^{-1}\).

Choose a small closed disc \(\Delta\) in a linearizing
coordinate of \(h_1\), with \(h_1(\Delta)\subset\operatorname{int}\Delta\).
Its image under the transverse conjugacy is a closed Jordan disc
\(\Delta'\) with \(h_2(\Delta')\subset\operatorname{int}\Delta'\). A Riemann map
from its interior to the unit disc sends the fixed point to zero.
The Schwarz lemma and the strict trapping inclusion give
\( |h_2'(0)|<1\), since equality would make the conjugated map a
rotation onto the whole disc. But
Lemma~\ref{lemma:periodic-leafwise-holonomy} gives \(h_2^6=\operatorname{Id}\),
a contradiction. The same argument for \(\Phi^{-1}\) proves the
equivalence.
\end{proof}

\noindent\textbf{Use of generative AI tools.}  The authors used ChatGPT (OpenAI) 
 to assist with language editing, LaTeX compilation and text grammar review.
All original mathematical statements, proofs, and references
are due to and were reviewed by the authors, who take full
responsibility for the accuracy, originality,
and final content of the manuscript.

\end{document}